\documentclass[10pt]{amsart}

\usepackage{amsmath, amsthm, amssymb,amsfonts,accents}
\usepackage[initials, alphabetic]{amsrefs}
\usepackage[mathscr]{eucal}

\usepackage[colorlinks=true, linktoc=page, linkcolor=webgreen, citecolor=webgreen, urlcolor=webbrown]{hyperref}
\usepackage[dvipsnames]{xcolor}
\definecolor{webgreen}{rgb}{0,.4,0}
\definecolor{webbrown}{rgb}{.4,0,0}

\usepackage[utf8]{inputenc} 
\usepackage[T1]{fontenc} 

\usepackage{stmaryrd}
\SetSymbolFont{stmry}{bold}{U}{stmry}{m}{n}

\usepackage{mathtools}
\usepackage{verbatim}
\usepackage{tikz}
\usepackage{graphicx}
\usetikzlibrary{arrows}
\usepackage{tikz-cd}
\usetikzlibrary{patterns}
\usetikzlibrary{bending}
\usetikzlibrary{arrows.meta}
\usetikzlibrary{braids}

\usepackage{enumitem}
\usepackage{stmaryrd}
\usepackage{thmtools}
\usepackage{geometry} 
\usepackage{float} 
\usepackage{wrapfig}
\usepackage[mathscr]{eucal}

\usepackage{geometry}
\usepackage{setspace}
\newtheorem{theorem}{Theorem}[section]
\newtheorem{state}{Theorem}

\newtheorem{statecor}[state]{Corollary}
\newtheorem{proposition}[theorem]{Proposition}
\newtheorem{lemma}[theorem]{Lemma}
\newtheorem{corollary}[theorem]{Corollary}

\theoremstyle{remark}
\newtheorem{Def}[theorem]{Definition}
\newtheorem{Rem}[theorem]{Remark}

\newtheorem{Not}[theorem]{Notation}
\newtheorem{Conv}[theorem]{Convention}

\theoremstyle{definition}
\newtheorem*{Ack}{Acknowledgements}
\newtheorem*{AI}{AI disclosure}

\numberwithin{equation}{section}

 \newenvironment{remark}
  {\pushQED{\qed}\Rem}
  {\popQED\endRem}
  
  \newenvironment{definition}
  {\pushQED{\qed}\Def}
  {\popQED\endDef}

  \newenvironment{notation}
  {\pushQED{\qed}\Not}
  {\popQED\endNot}

    \newenvironment{convention}
  {\pushQED{\qed}\Conv}
  {\popQED\endConv}

\makeatletter
\renewenvironment{proof}[1][\proofname]{\par
  \pushQED{\qed}%
  \normalfont \topsep6\p@\@plus6\p@\relax
  \trivlist
  \item[\hskip\labelsep
        \itshape
    #1\@addpunct{.}]\ignorespaces
}{%
  \popQED\endtrivlist\@endpefalse
}
\makeatother

\makeatletter
\def\figcaption{%
\H@refstepcounter{figure}%
\@dblarg{\@caption{figure}}}
\makeatother

\usepackage{datetime}
\renewcommand{\dateseparator}{, }
\newcommand{\todaymy}{\shortmonthname ~ {\the\day}\dateseparator \the\year}

\DeclareMathOperator{\GL}{GL}
\DeclareMathOperator{\PSL}{PSL}
\DeclareMathOperator{\SL}{SL}
\DeclareMathOperator{\U}{U}

\DeclareMathOperator{\OO}{O}

\DeclareMathOperator{\id}{id}
\DeclareMathOperator{\BSk}{BSk}

\DeclareMathOperator{\MS}{MS}

\DeclareMathOperator{\cd}{cdim}
\DeclareMathOperator{\Homeo}{Homeo}
\DeclareMathOperator{\Aut}{Aut}
\DeclareMathOperator{\Out}{Out}
\DeclareMathOperator{\Ad}{Ad}

\def\<{\langle}
\def\>{\rangle}

\def\F{\mathbb{F}}
\def\Z{\mathbb{Z}}
\def\H{\mathbf{H}}

\def\A{\mathbb{A}}
\def\C{\mathbb{C}}
\def\R{\mathbb{R}}

\def\A{\mathbb{A}}

\def \xt{\widetilde{x}}
\def \yt{\widetilde{y}}

\def \xb{\bar{x}}
\def \yb{\bar{y}}
\def \sb{\bar{\sigma}}

\def \st{\widetilde{\sigma}}
\def \ct{\widetilde{c}}

\def \heisr{\mathbb{H}_{\mathbb{R}}}
\def \heisz{\mathbb{H}_{\mathbb{Z}}}
\def \heisrz{\mathbb{H}_{r,\mathbb{Z}}}
\def \heis{\mathbb{H}}

\def\torus{}\renewcommand{\torus}{\mathbb{T}}

\makeatletter
\newcommand{\oprod}{\DOTSB\mathop{\mathpalette\oprod@\relax}\slimits@}
\newcommand{\oprod@}[2]{%
  \vbox{\offinterlineskip\m@th
    \setbox\z@\hbox{$#1\prod$}
    \hbox to \wd\z@{\oprod@arrow#1}
    \kern.15ex                           
    \box\z@}}
\newcommand{\oprod@arrow}[1]{%
  \ifx#1\displaystyle \rightarrowfill@\textstyle
  \else\ifx#1\textstyle \rightarrowfill@\scriptstyle
  \else \rightarrowfill@\scriptscriptstyle \fi\fi}
\makeatother

\title[Nil Seifert manifolds and double affine braid groups]{Nil Seifert manifolds and $K(\pi,1)$ spaces for double affine braid groups of type $\GL_n$}
\author{Bogdan Ion} 
\address{Department of Mathematics, University of Pittsburgh, Pittsburgh, PA 15260}
\email{bion@pitt.edu}
\author{Eve Roller}
\address{Delta College, Department of Mathematics, Main Campus, University Center, MI 48710}
\email{everoller@delta.edu}
\date{Dec 7, 2026}

\begin{document}

\begin{abstract}
We initiate the study of configuration spaces of points lying in distinct fibers of a Seifert 3-manifold, with the Heisenberg manifolds $\heis_r$  (the closed orientable Nil 3-manifolds fibered as principal $S^1$-bundles over the torus) as the first example. For each $n, r\geq 1$ we define and analyze the ordered and unordered configuration spaces, together with their gauge-equivalence variants, and we prove that both are $K(\pi,1)$. We obtain explicit presentations of their fundamental groups and show that $\pi_1(\U_n^g(\heis_r))$ is isomorphic to an  extension $\A_r^n$ of the double affine braid group of type $\GL_n$ by a central $r$-th root of its central generator, and that its HOMFLY braid skein algebra is the corresponding extension of the double affine Hecke algebra (DAHA). This furnishes a topological foundation for the Morton–Samuelson skein-theoretic realization of the DAHA of type $\GL_n$: the punctured torus quotient relation is recovered as the effect of restricting to a local trivialization of the $S^1$-bundle and the auxiliary Morton–Samuelson parameter acquires a clear geometric meaning as the class of a loop around a generic fiber. As consequences we show that the double affine Artin groups of type $\GL_n$ are torsion-free of finite cohomological dimension and we identify their center. We also show that mapping classes of the torus lift to the Heisenberg manifold. This gives an action of the braid group $B_3$, the mapping class group of the torus with one boundary component, on $\A^n_r$ and on the corresponding Hecke algebra, by topological versions of Cherednik's automorphisms.  Finally, we show that these fundamental groups have solvable word problem. Unlike for the spherical Artin groups, the solution cannot arise from a Garside structure as these groups contain discrete Heisenberg groups, so they are neither Garside nor CAT(0).
\end{abstract}

\maketitle 


\section{Introduction}

\subsection{}
We initiate the study of configuration spaces of distinct points associated to Seifert manifolds, with the Heisenberg manifold as a first example. The usual concept of configuration space of distinct points does not produce interesting objects for manifolds of dimension $d>2$ (the singular locus being of codimension $d$, they have trivial fundamental groups). For our configuration spaces the structure of Seifert fibration plays a crucial role: the points are required to be in distinct fibers. 

\subsection{}
As we explain below, in the case of the Heisenberg manifold, which is a Seifert fibration over the torus, the fundamental groups of such configuration spaces are the double affine Artin groups of type $\GL_n$ and related groups. This topological realization allows us to obtain the first results in the combinatorial and geometric group theory of the double affine Artin groups. As a result of a $K(\pi,1)$ result for our configuration spaces, we show that the double affine Artin groups of  type $\GL_n$ are torsion free and have finite cohomological dimension. We also show that these groups have solvable word problem, although, unlike the spherical Artin groups, they admit no Garside structure. Despite the fact that the double affine Artin groups are not associated to  Coxeter groups \cite{IS}*{Appendix B}, we expect that the double affine Artin groups satisfy all the standard conjectures for Artin-Tits braid groups as formulated, for example, in \cite{GP}*{Conjectures A-D}. There are already indications that these structural properties hold for families of braid groups outside the real Coxeter framework (e.g. \cites{Bess, DMM}), although the full extent of their validity is not yet clear. In \cite{IR-kpi1} we identify van der Lek's spaces \cite{lek-thesis} for the double affine Weyl groups of types $A^{(1)}_{n-1}$ and $C^{(1)}_n$ with spaces of configurations of points in distinct fibers of circle bundles over the torus and over the sphere with four points removed. This proves van der Lek's $K(\pi,1)$ conjecture, determines the center of the double affine Artin groups, and proves the solvability of the word problem for these types.

\subsection{} Another outcome of this point of view is a graphical calculus for the double affine Artin groups of type $\GL_n$ and the corresponding Hecke algebras, which in this context arise as braid skein algebras of the Heisenberg manifold. Our results put on a sound topological foundation the skein algebra interpretation \cite{morton2021dahas}*{Theorem 3.7} of the DAHA of type $\GL_n$, which in \cite{morton2021dahas} is constructed as a \emph{quotient} of the braid skein algebra of the punctured torus by an ad hoc relation (the MS local relation, see Figure \ref{MS skein}), with no topological explanation for the extra parameter $c$ associated to the puncture. In our interpretation, the DAHA of type  $\GL_n$ is precisely the HOMFLY braid skein algebra of $\heis_1$, no quotient is necessary, and the MS local relation is the price one pays for working in a local trivialization rather than on the full Heisenberg manifold. We refer to  \S\ref{sec: ms-heis} for the details. We expect that a graphical calculus for the representation theory of the double affine Hecke algebra of type $\GL_n$ can be developed, based on a diagrammatic category 
that relies on our graphical calculus.

\subsection{} 
Our point of view opens the way for the construction of Hecke algebras associated to higher genus surfaces as braid skein algebras (replacing the torus as the base of the Seifert fibration). There are already important related constructions in the higher genus setting in the literature \cites{Arth, Hikami}. There are important well established connections between spherical double affine Hecke algebras of type $\SL_2$ and the \emph{Kauffman bracket skein algebra} of the torus \cites{FG, KZ, Sam-thesis, Ter}. We will not comment further on these connections, but we emphasize that developments in \cites{MS-2, morton2021dahas} around the \emph{braid skein algebras} of the punctured torus are motivated by the connection between the  Kauffman bracket skein algebra of the punctured and  the elliptic Hall algebra. We hope to return to the connections between the skein theory of the Heisenberg manifold and the elliptic Hall algebra in a separate publication. 

\subsection{}
We now describe our results in more detail. The Heisenberg group $\heisr$ is one of the eight $3$-dimensional geometries (specifically, Nil) in Thurston's classification. The discrete Heisenberg group $\heisz$ is a subgroup of $\heisr$, and in fact $\heisr$ contains an entire family of subgroups which we denote $\heisrz$, parametrized by positive integers $r$. The $r$-Heisenberg manifold $\heis_r$ is a compact 3-manifold defined as the quotient space $\heisr/\heisrz$. Every $\heis_r$ is finitely covered by $\heis_1$ (\emph{the} Heisenberg manifold), and every closed Nil 3-manifold has some $\heis_r$ as a finite cover. Up to isomorphism, the $\heis_r$ are precisely the closed, orientable, Nil Seifert manifolds with a smooth base. The  corresponding versions of our results for closed orientable Nil Seifert manifolds with genuinely orbifold base (necessarily a sphere with cone points and orbifold Euler characteristic zero) can be treated similarly starting with the description of the braid groups of two-dimensional orbifolds in \cite{All}; we will not pursue this here. 

\subsection{}
We define and study the space $\U_n(\heis_r)$ of configurations of $n$ points in the Heisenberg manifold $\heis_r$ and the closely related space $\U_n^g(\heis_r)$ of configurations under gauge equivalence. All these spaces are defined by removing a codimension $2$ (singular) locus from the relevant $n$-fold Cartesian product. Our first main result is the following (Corollaries \ref{cor: Kpi1-heis}, \ref{cor: fibration-gauge}).

\begin{state}\label{state-A}
The configuration spaces $\U_n(\heis_r)$,  $\U_n^g(\heis_r)$ are  $K(\pi,1)$.
\end{state}
This implies that the integer group cohomology of each fundamental group can be identified with the integer cohomology of the corresponding configuration space. Together with the fibrations over the configuration space of points on the torus, this gives the following consequences.
\begin{state}[Theorem \ref{cor: cd}]\label{state-B}
The fundamental groups of $\U_n(\heis_r)$ and  $\U_n^g(\heis_r)$  have finite cohomological dimension. More precisely,
 $$\cd \pi_1(\U_n(\heis_r))= 2n+1\quad \text{and}\quad \cd \pi_1(\U_n^g(\heis_r))=n+2.$$
\end{state}

\begin{statecor}\label{state-C}
The fundamental groups of $\U_n(\heis_r)$,  $\U_n^g(\heis_r)$  are torsion free.
\end{statecor}

Theorem \ref{state-A} is proved by analyzing the various homotopy long exact sequences arising from the fibration of $\heis_r$ over the torus.  The relevant configuration spaces do admit locally trivial fibration structures, and the $K(\pi,1)$ results propagate through fiber bundles starting from the $K(\pi,1)$ theorem for the configuration space of points on the torus. 

\subsection{}
The resulting short exact sequences of fundamental groups lead to presentations for the fundamental groups for the configuration spaces  $\U_n(\heis_r)$ and  $\U_n^g(\heis_r)$. We denote by $\A^n$  the double affine braid group of type $\GL_n$ and by $\A_r^n$ an extension of $\A^n$ by a central $r$-th root of $q$; see Definition  \ref{def: GL-daag} and Definition \ref{def: GL-daag/daha-r} for the precise definitions.

\begin{state}[Theorem \ref{cor: pi1-gauge}] \label{state-D}
The fundamental group of $\U_n^g(\heis_r)$ is isomorphic to $\A_r^n$.
\end{state}

The fundamental group of $\U_n(\heis_r)$ acquires also an explicit presentation (Theorem \ref{thm: pi1-heis}). It is akin to the group $\A_r^n$ (which is a quotient of $\pi_1(\U_n(\heis_r))$), but it does not seem to have appeared before in the literature.

\subsection{} One of the main conjectures of Artin-Tits groups is the description of their center, which is expected to be trivial if the Artin group is not spherical. It is known \cite{JS} that for Artin-Tits groups the center conjecture follows from the  $K(\pi, 1)$ property;  the proof of the $K(\pi, 1)$ property was announced for all  Coxeter groups of finite rank in a preprint whose main result is formalized in Lean \cite{OAI-Artin}. For the double affine Artin groups, the configuration spaces of Theorem \ref{state-A} allow us to show that the center of $\A^n_r$ is the infinite cyclic group generated by the element $q$ in Definition \ref{def: GL-daag/daha-r} (Corollary \ref{cor: center}).
\begin{statecor}[Corollary \ref{cor: center}] \label{state-center}
For $n,r\geq 1$, the center of $\A^n_r$ is the infinite cyclic group generated by $q$ in Definition \ref{def: GL-daag/daha-r}.
\end{statecor}

\subsection{}

The $n$-braid skein algebras of the Heisenberg manifold are obtained by imposing the HOMFLY skein relations on the group algebra of the relevant fundamental group. We denote the braid skein algebras associated to  $\U_n(\heis_r)$ and  $\U_n^g(\heis_r)$  by  $\BSk_n(\heis_r)$ and $\BSk^g_n(\heis_r)$, respectively. As before, we denote by $\H^n_{q,t}$ the double affine Hecke algebra of type $\GL_n$ and by $\H^n_{r, q,t}$ an extension of $\H^n_{q,t}$ by a central  $r$-th root of $q$; see Definitions  \ref{def: GL-DAHA} and \ref{def: GL-daag/daha-r} for the precise definitions.

\begin{statecor}[Corollary \ref{cor: skein-daha}] \label{state-E}
 The  algebras  $\BSk_n(\heis_r)$, $\BSk_n^g(\heis_r)$ and $\H^n_{r, q,t}$ are isomorphic.
 \end{statecor}
 
The Morton-Samuelson braid skein algebra of the punctured torus $\BSk^{\MS}_n(\torus^*)$, which is known to be isomorphic to $\H^n_{q,t}$  \cite{morton2021dahas}*{Theorem 3.7} has a clear topological relationship with  $\BSk_n^g(\heis_r)$, explained in \S\ref{sec: ms-heis}. In \cite{IR-kpi1} we show that the braid skein algebras associated to special configurations of points on the Heisenberg manifold are isomorphic to the double affine Hecke algebras of type $\PSL_n$.

\subsection{}
The topological realization in Theorem \ref{state-D} and Corollary \ref{state-E} provides a natural action of mapping classes on $\A^n_r$ and on the Hecke algebra. Homeomorphisms of the torus that are the identity near a disk containing the puncture and the base points lift, through a trivialization of $\heis_r$ over the complement of the puncture, to fiber-preserving homeomorphisms of $\heis_r$ that commute with the circle action. They therefore act on $\U_n^g(\heis_r)$ and fix the base point. Let $\Gamma$ be the mapping class group of the torus with one boundary component; $\Gamma$ is isomorphic to $B_3$, the braid group on three strands. Its quotient by the subgroup generated by the Dehn twist $t_\partial$ about the boundary is $\SL_2(\Z)$, the mapping class group of the punctured torus.

\begin{state}[Theorem \ref{thm: B3}, Corollaries \ref{cor: SL2-out} and \ref{cor: B3-daha}]\label{state-F}
The action of the mapping classes on the fundamental group $\pi_1(\U_n^g(\heis_r))$ gives group morphisms $\Gamma\to\Aut(\A^n_r)$ and $\SL_2(\Z)\to\Out(\A^n_r)$ lifting the standard action on $\Z^2$. These descend to actions on $\H^n_{r,q,t}\cong\BSk^g_n(\heis_r)$.
\end{state}

For $r=1$, Theorem \ref{state-F} is  a topological realization of the known algebraic construction of the $B_3$ action on $\A^n$ and $\H^n_{q,t}$ \cites{Ch-book, SV}.

\subsection{} In the final section we investigate the word problem for the fundamental groups $\pi_1(\U_n(\heis_r))$ and $\pi_1(\U_n^g(\heis_r))$. The fibrations of these spaces over $\U_n(\torus)$ reduce it to the word problem for the braid group of the torus, which is known to be solvable \cite{G-M}*{\S6}.

\begin{state}[Theorem \ref{thm: G-word}]
For $n,r\geq 1$, the groups $\pi_1(\U_n(\heis_r))$ and $\pi_1(\U_n^g(\heis_r))\cong\A^n_r$ have solvable word problem.
\end{state}
Unlike in the case of the spherical Artin groups, this solution cannot come from a Garside structure. The elements $X_1\cdots X_n$ and $Y_1\cdots Y_n$ generate a discrete Heisenberg group in $\A^n_r$, so neither $\A^n_r$ nor $\pi_1(\U_n(\heis_r))$ is biautomatic, and neither acts properly and cocompactly by isometries on a CAT(0) space (Proposition \ref{prop: heis-sub}).

\subsection{} The main elements in proof of Theorem \ref{state-A} are the Seifert fibration structure and the classical Fadell--Neuwirth theorem for surfaces. The 3-manifold input is minimal. Our main contribution with respect to Theorem \ref{state-A} is not technical, but conceptual,  specifically, the definition of configuration spaces in this setting. The $K(\pi,1)$ property in this setting and the identification of the fundamental groups is what make possible the skein-theoretic and cohomological consequences about double affine Artin groups of type $\GL_n$, which are new. The underlying principles are valid for any closed orientable Nil Seifert manifold (with general orbifold base).

\subsection{Structure of the paper} Sections \ref{sec: notation}  and \ref{sec: preliminaries} fix the notation and collect the preliminaries used throughout: Seifert manifolds and their Seifert invariants; the definition of $\heis_r$ and its identification with the Seifert fibration $M(1;(1,r))$; the known presentations of the braid group of the torus and the punctured torus; the graphical calculus for braids in the thickened torus; the Morton–Samuelson braid skein algebra of the punctured torus; and the double affine braid group and Hecke algebra of type $\GL_n$ and their extensions $\A_r^n$ and $\H^n_{r,q,t}$. 

Section \ref{sec: heis-config} introduces the configuration spaces of points (ordered, unordered, with and without gauge equivalence) on $\heis_r$; establishes the fibration structures relating them to configuration spaces of the torus; proves the $K(\pi,1)$
property; extends the graphical calculus to $\heis_r$;
obtains presentations of $\pi_1(\U_n(\heis_r))$
 and $\pi_1(\U_n^g(\heis_r))$, the latter identified with $\A_r^n$
of the double affine braid group of type $\GL_n$; and identifies the center of $\A_r^n$.

Section \ref{sec: heis-MS} defines the braid skein algebras $\BSk_n(\heis_r)$
and $\BSk_n^g(\heis_r)$
as quotients of the relevant group algebras by the HOMFLY skein relation; identifies both with $\H^n_{r,q,t}$; and explains how the Morton–Samuelson construction is recovered 
as the restriction of our skein algebra to paths that stay in a local trivialization chart of the circle bundle over the torus, with the MS skein relation recording the contribution of homotopies that leave the trivialization chart.

Section \ref{sec: B3} constructs an action of the braid group $B_3$, realized as the mapping class group of the torus with one boundary component, on $\pi_1(\U_n^g(\heis_r))$ and $\pi_1(\U_n(\heis_r))$ by automorphisms;  it computes explicitly the action of the two Dehn twists generating $B_3$ (Theorem \ref{thm: B3}) and the action of the Dehn twist about the boundary; and obtains morphisms $B_3\to\Aut(\A^n_r)$ and $\SL_2(\Z)\to\Out(\A^n_r)$.

Section \ref{sec: word} studies the word problem. We prove that the fundamental groups of \S4 have solvable word problem, show that they contain discrete Heisenberg groups and hence admit no Garside structure, and are not CAT(0).

\begin{Ack}
The results in \S\ref{sec: heis-config}-\ref{sec: heis-MS} are part of the second author's  PhD dissertation \cite{R-thesis} at the University of Pittsburgh. We thank John Clever for comments on an earlier version of manuscript. The work of BI was partially supported by  the  Simons Foundation grant 420882.
\end{Ack}
\section{Notation}\label{sec: notation}

\subsection{} The unit element of a group  will generally be denoted by $1$. Often, we will abuse notation and simply write $1$ for the trivial group $\{1\}$. The symmetric group of degree $n$ is denoted by $\mathfrak{S}_n$. If $a$ and $b$ are elements of a group, their commutator $aba^{-1}b^{-1}$ is denoted by $[a,b]$.

\subsection{} All topological spaces that we consider are locally compact Hausdorff spaces. We denote $S^1=\R/\Z$, $\torus=\R^2/\Z^2$, $\torus^*$ the punctured torus. We consider $S^1$ and $\torus$ as oriented manifolds, with the orientation inherited from the standard orientation of $\R$ and, respectively, $\R^2$. We will denote by $D^2\subset \R^2$ the open unit disk centered at $0$.

\subsection{}  Let $G$ be a group, let $\tt{X}$ be a subset of $G$, and let $\tt{X}^{-1}$ be the set of the inverses of the elements in $\tt{X}$. Let $\tt{R}$ be a set of words in elements of  $\tt{X}\cup \tt{X}^{-1}$. We write  $G=\langle \tt{X}~ |~ \tt{R} \rangle$  if 
 $G$ is generated by  $\tt{X}$ with relations $\tt{R}$, i.e. if $G$ is isomorphic to the quotient of the free group generated by $\tt{X}$ by the normal subgroup generated by $\tt{R}$.


\section{Preliminaries}\label{sec: preliminaries}

\subsection{Group extensions}  \label{sec: presentation}
Let $A, E, G$ be groups. If 
$
1 \xrightarrow[]{} A  \xrightarrow[]{f}  E  \xrightarrow[]{g}  G\xrightarrow[]{} 1    
$
 is a  short exact sequence  in the category of groups, we say that  $E$ is an extension of  $G$ by $A$. Up to isomorphism of short exact sequences, we can assume that $A$ is a subgroup of $E$ and $f$ is the canonical inclusion. Note that $A$ is necessarily a normal subgroup of $E$. We briefly describe how presentations of $A$ and $G$ by generators and relations induce a similar presentation $E$.

We first introduce some notation. Let   $A=\langle \tt{Y}~ |~ \tt{S}\rangle$ and $G=\langle \bar{\tt{X}}~ |~  \bar{\tt{R}}\rangle$. For each $\bar{x}\in \bar{\tt{X}}$, pick an element $x \in E$ such that $g(x)=\bar{x}.$ Let ${\tt{X}}=\{x | \bar{x}\in \bar{\tt{X}} \}$. To each word $\bar{w}\in \bar{\tt{X}}\cup \bar{\tt{X}}^{-1}$ associate the  word  $w \in \tt{X} \cup \tt{X}^{-1}$ obtained by replacing each letter in $\bar{\tt{X}}\cup \bar{\tt{X}}^{-1}$ with the corresponding letter in $\tt{X}\cup  \tt{X}^{-1}.$ In particular, we can do this for each $\bar{\tt{r}}\in \bar{\tt{R}}$. Observe that $g(\tt{r})=\bar{1}$.  In consequence, there is a word $w_{\tt{r}}$ in $\tt{Y} \cup \tt{Y}^{-1}$, such that $\tt{r}=w_{\tt{r}}$. Define 
\begin{equation}\label{eq: r}
{\tt{R}}=\{ {\tt{r}} w_{\tt{r}}^{-1} | \bar{\tt{r}}\in \bar{\tt{R}} \}.
\end{equation}
Finally, because $A$ is normal in $E$, for each $y \in \tt{Y}$ and $x \in \tt{X}$, $xyx^{-1}\in A$. Therefore, there is a word $w_{x,y}$ in $\tt{Y} \cup \tt{Y}^{-1}$ such that $w_{x,y}=xyx^{-1}.$ Let 
\begin{equation}\label{eq: t}
{\tt{T}}=\{xyx^{-1}w_{x,y}^{-1}| x \in {\tt{X}}, y \in {\tt{Y}}\}.
\end{equation}
For the following result we refer to \cite{holt2005handbook}*{Theorem 2.55}.

\begin{theorem}\label{thm: presentation}
Let $E$ be an extension of  $G=\langle \bar{\tt{X}} ~|~  \bar{\tt{R}}\rangle$  by $A=\langle \tt{Y} ~|~ \tt{S}\rangle$. With the notation above, $E$ has the presentation
    $$E=\langle \tt{X} \cup \tt{Y} ~\vert~ \tt{R} \cup \tt{S} \cup \tt{T} \rangle.$$
\end{theorem}


\subsection{Fiber Bundles}
As usual, an $F$-bundle is a locally trivial fibration with fiber homeomorphic to $F$. We will use the well known homotopy lifting property (with respect to CW complexes) of fiber bundles   and the induced homotopy long exact sequence (see, e.g. \cite{algtop}*{Theorem 4.41, Theorem 4.48}).

\begin{theorem}\label{thm: les}
Let  $p: E \to B$ be an $F$-bundle. Fix basepoints $b_0 \in B$ and $x_0 \in F=p^{-1}(b_0)$. Then, the map $p_*: \pi_n(E,F,x_0) \to \pi_n(B, b_0)$ is an isomorphism for all $n\geq 1$. If $B$ is path-connected, there is a long exact sequence
\begin{equation}\label{eq: bun}
  \cdots \to \pi_n(F, x_0) \to \pi_n(E, x_0) \xrightarrow[]{p_*} \pi_n(B, b_0) \to \pi_{n-1}(F, x_0) \to \cdots \to \pi_0(E, x_0) \to 1.
\end{equation}
\end{theorem}
We will repeatedly make use of the following straightforward consequences of Theorem \ref{thm: les}.
\begin{corollary} \label{cor: Kpi1}
Let  $p: E \to B$ be an $F$-bundle.
\begin{enumerate}[label=(\roman*)]
\item If $F$ and $B$ are $K(\pi,1)$, then $E$ is $K(\pi,1)$;
\item If $F$ is connected and $E$ and $B$ are $K(\pi,1)$, then $F$ is $K(\pi,1)$;
\item If $F$ is $K(\pi,0)$ and $E$ is $K(\pi,1)$, then $B$ is  $K(\pi,1)$.
\end{enumerate}
\end{corollary}

\subsection{Principal bundles}\label{sec: pb}
 Let $G$ be a topological group. A principal $G$-bundle is a fiber bundle $p: E\to B$ with a continuous (right) action of  $G$ on $E$ that preserves the fibers  and such that the $G$ action on each fiber  is free and transitive. In particular, the orbit space $E/G$ is homeomorphic to $B$. 

Let $G=H\ltimes K$ be a semi-direct product of topological groups, and let $p:E\to B$ be a principal $G$-bundle. Denote by $\pi_K: E\to E/K$ and $\pi_H: E\to E/H$ the canonical maps, which give structures of $K$-principal bundle and $H$-principal bundle, respectively. 
\begin{equation}\label{eq: comm}
\begin{tikzcd}
E \arrow[r, "\pi_H"] \arrow[d,"\pi_K"] & E/H \arrow[d, "p_K"]\\
E/K \arrow[r, "p_H"] & B
\end{tikzcd}
\end{equation}
The  unique induced maps $p_H: E/K\to B$ and $p_K: E/H\to B$ with the property that $$p=p_K\pi_H=p_H\pi_K,$$  are necessarily continuous and open. Because $K$ is a normal subgroup, $p_H: E/K\to B$ is a principal $H$-bundle. In general, $p_K$ is not a principal $K$-bundle, and might not even be a locally trivial $K$-fibration, but there are important examples when this is the case (e.g. for  the $B$-principal bundle  $G\to G/B$, where $G$ is a complex reductive group, $B=T\ltimes U$ is a Borel subgroup, and $T$, $U$ are the maximal torus and the unipotent radical of $B$, respectively, the induced map $G/T\to G/B$ is a locally trivial $T$-bundle). For our purposes, it is enough consider the situation when $H$ is discrete and $K$ is connected.

\begin{proposition}\label{prop: fibration}
Let $G=H\ltimes K$ be a semi-direct product of topological groups, with $H$ discrete. Let $p:E\to B$ be a principal $G$-bundle. Then, the induced map $$p_K: E/H\to B, ~~ p_K(eH)=p(e),$$ is a locally trivial $K$-fibration. 
\end{proposition}

\begin{proof}
    Fix points $b_1 \in B$ and $e_1\in E$ such that $p(e_1)=b_1$. Let  $V_1$ be a neighborhood of $b_1$ so that $p_H^{-1}(V_1) \cong V_1 \times H$.   Fix a neighborhood $U_1$ of $\pi_K(e_1)$ such that $\pi_K^{-1}(U_1) \cong U_1\times K$. By replacing $U_1$ and $V_1$ with smaller open sets, we can assume that $p_H(U_1)= V_1$. Denote by $F_1: \pi_K^{-1}(U_1) \xrightarrow{\sim} U_1 \times K$ the local trivialization. We will construct a trivialization
 $\widetilde{F}: p_K^{-1}(V_1) \xrightarrow{\sim} V_1 \times K$.

    \par For each $\sigma \in H$, define $e_\sigma=e_1\cdot \sigma$, $p_\sigma=\pi_K(e_\sigma)$, and $U_\sigma=U_1\cdot \sigma$. Of course, $p_H^{-1}(V_1)=\coprod_{\sigma\in H} U_\sigma $. Since, $\pi_K$ is equivariant with respect to the $H$-action, we can define a local trivialization $F_{\sigma}: \pi_K^{-1}(U_{\sigma}) \xrightarrow{\sim} U_{\sigma} \times K$ as the unique homemorphism that makes the following diagram commutative,
  \begin{equation}
\begin{tikzcd}
\pi_K^{-1}(U_1) \arrow[r, "F_1"] \arrow[d,"\sigma"] & U_1\times K \arrow[d, "\sigma"]\\
\pi_K^{-1}(U_\sigma)  \arrow[r, "F_\sigma"] & U_\sigma\times K
\end{tikzcd}
\end{equation}  
where the right downward map is given by  the action of $\sigma$ on the left factor.   Define the homeomorphism 
$$
F=\coprod_{\sigma\in H}F_\sigma: p^{-1}(V_1)=\pi^{-1}_Kp^{-1}_H(V_1)=\coprod_{\sigma\in H} \pi_K^{-1} (U_\sigma) \xrightarrow{\sim} \coprod_{\sigma\in H} U_\sigma\times K=p^{-1}_H(V_1)\times K.
$$
Remark that $F$ is equivariant with respect to the $H$-action.

Because the diagram \eqref{eq: comm} is commutative, we have $p_K^{-1}=\pi_H(p^{-1}(V_1))$. Furthermore, because $F$ is an $H$-equivariant homeomorphism, and the fibers of $\pi_H$ and $p_H$ are $H$-orbits, we obtain that there exists a bijective map 
$\widetilde{F}: p_K^{-1}(V_1) \to V_1\times K$ such that the diagram 
  \begin{equation}\label{eq: comm-2}
\begin{tikzcd}
\coprod_{\sigma\in H} \pi_K^{-1} (U_\sigma) \arrow[r, "F"] \arrow[d,"\pi_H"] &  \coprod_{\sigma\in H} U_\sigma\times K  \arrow[d, "p_H\times \id_K"]\\
p_K^{-1}(V_1)  \arrow[r, "\widetilde{F}"] & V_1\times K
\end{tikzcd}
\end{equation} 
is commutative.
Because $\pi_H$ is open, and $F$ and $p_H$ are continuous,  the map $\widetilde{F}$ is continuous. Since $F$ and $p_H$ are open and $\pi_H$ is continuous, the map $\widetilde{F}$ is open. In conclusion, $\widetilde{F}$ is a homeomorphism and $p_K$ is a locally trivial $K$-fibration.
\end{proof}


\subsection{Seifert manifolds}\label{sec: seifert}
We summarize some facts and terminology from the theory of Seifert fibrations. We refer to \cite{JN} for a more comprehensive treatment.
 A \emph{Seifert fibration} is a triple $(M, F,\pi)$ where $M$ is an oriented $3$-manifold, $F$ is a surface, and $\pi:M\to F$ is a continuous map with the following property:  for any $x\in F$ there exists 
 \begin{enumerate}
 \item  an neighborhood $x$, which for convenience we assume it to be the open disk $D^2$ (with $x=0$),
 \item relatively prime integers  $p_x,q_x$, with $p_x\neq 0$,
 \item a homeomorphism $\varphi_x:D^2\times S^1\cong\pi^{-1}(D^2)$,
 \end{enumerate}
such that the map $\pi \varphi_x: D^2\times S^1\to D^2$ is given by $ \pi \varphi_x(rt_1,t_2)\mapsto rt_1^{p_x}t_2^{q_x}$, $r\in [0,1],~t_1,t_2\in S^1$. 

A \emph{Seifert manifold} shall be understood as a three-dimensional manifold together with a fixed Seifert fibration, and a morphism of Seifert manifolds shall be understood as a  morphism of Seifert fibrations.

If $p_x\neq \pm 1$ we say that the fiber $\pi^{-1}(x)$ is \emph{singular}, and we call $x$ a singular point of $F$; a fiber of $\pi$, or point of $F$, is said to be \emph{regular} if it is not singular. It is clear from the definition that singular fibers and singular points are isolated. For our purposes it is enough to restrict to the case when $F$ is closed, connected, and oriented. We also assume that $F$, and implicitly $M$, is compact. As a consequence, $M$ has finitely many singular fibers. All fibers are regular if and only if $(M, F,\pi)$  is an $S^1$-bundle. 

The Seifert fibration $(M,F,\pi)$ is the result of Dehn surgery on some fibers (the singular fibers of $\pi$) of the trivial $S^1$-bundle over $F$. This information is encoded in  data  $(g, (\alpha_1,\beta_1), \dots,(\alpha_n,\beta_n))$, called the \emph{Seifert invariant}, where $g\geq 0$ is the genus of $F$,  $\alpha_i,\beta_i\in \Z$ are the  pairs of relatively prime integers associated to the singular fibers. In terms of the Dehn surgery, the pairs $(\alpha_i, \beta_i)$ have the following description. Let $D_i^2\subset F$ be the open disk around the point $x_i$, $F_0=F-(D^2_1\cup\dots\cup D^2_n)$, and $M_0=F_0\times S^1$. Denote  $\mathbf{q}_i=\partial D^2_i\times\{1\}$ (oriented as $-\partial F_0$),  $\mathbf{h}_i=\{1\}\times S^1$, and $\mathbf{m}_i=\partial D^2\times \{1\}$, $\boldsymbol{\ell}_i=\{1\}\times S^1$, the \emph{meridian} and \emph{longitude} of the solid torus $T_i=\overline{D^2_i}\times S^1$. The Dehn surgery identifies $\mathbf{m}_i$ with $\alpha_i \mathbf{q}_i+\beta_i\mathbf{h}_i$, and $\boldsymbol{\ell}_i$ with  $\alpha_i^\prime \mathbf{q}_i+\beta_i^\prime \mathbf{h}_i$ in the homology of $\partial T_i$; the pair $(\alpha^\prime_i, \beta^\prime_i)$ satisfies the equality $\alpha_i\beta^\prime_i-\alpha^\prime_i\beta_i=1$.

Different Seifert invariants can produce isomorphic Seifert manifolds; the relationship between the Seifert invariants of isomorphic Seifert manifolds is described in \cite{JN}*{Theorem 1.5}.  However, a Seifert manifold is uniquely determined by its unique (up to the permutation of indices) Seifert invariant  in \emph{normal form} $(g, (1,\beta_0), (\alpha_1,\beta_1), \dots,(\alpha_n,\beta_n))$, $0<\beta_i<\alpha_i$, $1\leq i\leq n$; the Seifert manifold constructed by Dehn surgery, as described above, is denoted by $M(g; (1,\beta_0),  (\alpha_1,\beta_1), \dots,(\alpha_n,\beta_n))$. The Heisenberg manifolds, described in the following section, are Seifert fibrations over $F=\torus$ with $n=0$, therefore $S^1$-bundles. All such manifolds can also be constructed as oriented $\torus$-bundles over $S^1$, more precisely as the mapping torus of $\torus$  associated to a parabolic (i.e. trace $2$) automorphism of $\torus$. 

\subsection{The  \texorpdfstring{$r$-}~Heisenberg Manifold}\label{sec: heis}

The $3$-dimensional \emph{real Heisenberg group} $\heisr$ is the group of $3\times3$ real, upper triangular, unipotent matrices. Let $r\in \Z_{>0}$. The \emph{discrete $r$-Heisenberg group} $\heisrz$ is the subgroup of $\heisr$ that consists of matrices with $\frac{1}{r}\Z$ entries in top right corner, and $\Z$ entries everywhere else. To avoid writing down matrices, we employ the following notation. 
\begin{notation}\label{triple-notation}
    The triple $\<x,y;z\>$ refers to the matrix
    $\left[\begin{smallmatrix}
        1 & x & z/r\\ 0 & 1 & y \\ 0 & 0 & 1
    \end{smallmatrix}\right]\in \heisr$.
\end{notation}
With this notation, the matrix multiplication takes the form
\begin{equation}
\<x_1,y_1;z_1\>\cdot \<x_2,y_2;z_2\> = \<x_1+x_2,y_1+y_2; z_1+z_2+ rx_1y_2\>.
\end{equation}
With the notation $a=\<1,0;0\>$, $b=\<0,1;0\>$, $k=\<0,0;1\>$, the group $\heisrz$ can be described as the group generated by $a$, $b$, and $k$, with the relations
\begin{subequations}
\begin{equation}
 [a,b]=k^{r},
\end{equation}
\begin{equation}
k \text{ is central}.
\end{equation}
\end{subequations}
The center of $\heisr$ is $Z_\R=\{\<0,0,z\>~|~z\in \R\}$ and that of  $\heisrz$ is $Z_{r,\Z}=Z_\R\cap \heisrz=\{\<0,0,z\>~|~z\in \Z\}$.

The right action by multiplication of $\heisrz$ on $\heisr$ is properly discontinuous. The \emph{$r$-Heisenberg manifold} $\heis_r$ is defined as the space of orbits  $\heisr/\heisrz$.  We denote $$[x,y;z] =\<x,y;z\>\heisrz \in \heis_r.$$

The canonical group morphism $\heisr\to \heisr/Z_\R \simeq \R^2$ descends to a differentiable map $\heis_r\to \torus$. This is a fibration with fiber $$S^1\simeq \R/\Z \simeq Z_\R/Z_{r,\Z},$$ hence an $S^1$-bundle over $\torus$. The $r$-Heisenberg manifold is an oriented manifold. We fix an orientation as follows. Consider the standard  orientations of $\torus=\R^2/\Z^2$ and $S^1={\R/\Z}$. The orientation on $\heis_r$ is chosen so that it matches locally the standard orientation on $\torus\times S^1$. Since $\heisr$ is simply connected, the fundamental group $\pi_1(\heis_r)$ is isomorphic to $\heisrz$.

The Heisenberg group $\heisr$ is one of the eight $3$-dimensional geometries (specifically, Nil) in Thurston's classification \cite{scott}.
If $M$ is a closed oriented 3-manifold modeled on Nil, then it has the structure of a surface bundle  with torus fibres over a 1-dimensional orbifold. It is well-known  that a closed  3-manifold modeled on Nil has a natural Seifert fibration (see, e.g. \cite{scott}*{pg. 469}). Up to isomorphism, the $\heis_r$ are precisely the closed, orientable, Nil Seifert manifolds with a smooth base (equivalently, principal $S^1$-bundles over $\torus$ with nonzero Euler number). As a Seifert fibration, $\heis_r$ is isomorphic to $M(1; (1,r))$.  For the reader's convenience, we include the details of this description, which also plays a role in establishing   the relationship between the braid skein algebra of the Heisenberg manifold and the Morton-Samuelson braid skein algebra in \S\ref{sec: heis-MS}.

\begin{proposition}\label{prop-heis-seifert}
As a Seifert manifold, $\heis_r$ is isomorphic to $M(1; (1,r))$.
\end{proposition}
\begin{proof}
Note that, for $x,y,z\in\R$ we have $[x+1,y;z]=[x,y;z]$ and $[x,y+1;z]=[x,y;z-rx]$. Moreover, for fixed $(x,y)\in\R^2$, $[x,y;z]=[x,y;z']$ if and only if $z-z'\in\Z$. We write $[x,y]\in\torus$ for the image of $(x,y)\in\R^2$.

Let $D\subset\torus$ be the image of the open square $\left(\frac{13}{16},\frac{15}{16}\right)^2$. It is an open disk centered at $[\frac78,\frac78]$, and $\overline D$ is the image of $\left[\frac{13}{16},\frac{15}{16}\right]^2$. We orient $\partial D$ as the boundary of $D$.  The map
$$
\Psi:\overline D\times S^1\to \heis_r,\qquad \Psi([x,y],z)=[x,y;z],\quad (x,y)\in\left[\tfrac{13}{16},\tfrac{15}{16}\right]^2,
$$
is an $S^1$-equivariant homeomorphism onto $\pi^{-1}(\overline D)$.

To construct  a trivialization over $\torus-D$, fix a continuous function $\rho:[0,1]\to[0,1]$ with $\rho=0$ on $[0,\frac78]$ and $\rho=1$ on $[\frac{15}{16},1]$; for example, $\rho(y)=\min\{1,\max\{0,16y-14\}\}$. For $x\in\R$, let $\hat x$ be the unique element of $(x+\Z)\cap(-\frac18,\frac78]$. Define
\begin{equation}\label{eq: section}
\eta:\torus-D\to\heis_r,\qquad \eta([x,y])=[x,y;\,r\hat x\rho(y)],\qquad x\in\R,\ 0\leq y\leq 1.
\end{equation}
The map $\eta$ is a well-defined continuous section of $\pi$ over $\torus-D$, and
$$
\Phi_r:(\torus-D)\times S^1\to\heis_r,\qquad \Phi_r([x,y],z)=[x,y;\,z+r\hat x\rho(y)],
$$
is an $S^1$-equivariant homeomorphism onto $\pi^{-1}(\torus-D)$. Note that
\begin{equation}\label{eq: s-canonical}
\eta([x,y])=[x,y;0]\quad\text{and}\quad \Phi_r([x,y],z)=[x,y;z]\qquad\text{if } 0\leq y\leq\tfrac78 .
\end{equation}

We now describe the gluing map. Let $[x,y]\in\partial D$, with $(x,y)$ in the boundary of $\left[\frac{13}{16},\frac{15}{16}\right]^2$. Then $\Psi([x,y],z)=[x,y;z]=\Phi_r([x,y],z-r\hat x\rho(y))$. Hence the diagram
\begin{equation}\label{eq: cd}
\begin{tikzcd}
\partial D \times S^1  \arrow[r,hook]  & (\torus - D) \times S^1 \arrow[d, hook, "\Phi_r"] \\
&  \heis_r \\
\partial D \times S^1 \arrow[uu, "\Omega_r", "\sim" {rotate=90, anchor=north} ] \arrow[r, hook] & \overline{D} \times S^1 \arrow[u, hook, "\Psi"']
\end{tikzcd}
\end{equation}
commutes, where
$$
\Omega_r(p,z)=(p,z+\omega_r(p)),\qquad \omega_r([x,y])=-r\hat x\rho(y)\in\R/\Z .
$$
The real-valued function $-r\hat x\rho(y)$ on $\partial D$ vanishes on the bottom side. It is continuous except at the point $[\frac78,\frac{15}{16}]$ of the top side, where $\rho=1$. When $\partial D$ is traversed positively, the top side is traversed with $x$ decreasing. So at this point $\hat x$ jumps by $+1$, and the function jumps by $-r$. Consequently, a continuous lift of $\omega_r$ to $\R$ increases by $r$ along $\partial D$; that is, $\omega_r$ has degree $r$.

Following the notation of \S\ref{sec: seifert}, let $F_0=\torus-D$ and fix $p_0\in\partial D$. In $\partial F_0\times S^1$, let $\mathbf{q}=\partial D\times\{0\}$, oriented as $-\partial F_0$ (that is, as the boundary of $D$), and $\mathbf{h}=\{p_0\}\times S^1$. Let $\mathbf{m}=\partial D\times\{0\}$ and $\boldsymbol{\ell}=\{p_0\}\times S^1$ be the meridian and the longitude of the solid torus $T=\overline D\times S^1$. The maps $\Phi_r$ and $\Psi$ preserve the orientation fixed in \S\ref{sec: heis}, and $\heis_r$ is obtained by gluing $T$ to $F_0\times S^1$ along $\Omega_r$. Since $\Omega_r(p,0)=(p,\omega_r(p))$ and $\omega_r$ has degree $r$, the gluing identifies $\mathbf{m}$ with $\mathbf{q}+r\mathbf{h}$ and $\boldsymbol{\ell}$ with $\mathbf{h}$ in the homology of $\partial T$. Therefore $\heis_r$ is the Seifert manifold $M(1;(1,r))$.
\end{proof}

\begin{remark}
The square $\overline D\subset\left(\frac34,1\right)^2$ lies in the component of the complement of the loops in Figures \ref{xbyb gen} and \ref{sb gen} that contains the puncture.
By \eqref{eq: s-canonical}, $\Phi_r$ agrees with the canonical coordinates over the strip $0\leq y\leq\frac78$. This strip contains the base points and the loops $\xb_k$ and $\sb_k$ of \S\ref{sec: heis-config}, because $0<u_k\leq\frac34$. A loop $\yb_k$ crosses the strip $\frac78\leq y\leq\frac{15}{16}$, over which $\eta$ rises by $ru_k$.
\end{remark}

\begin{convention}\label{conv: D}
From now on, $D$, $\Psi$, $\eta$, $\Phi_r$, and $\Omega_r$ are as in the proof of Proposition \ref{prop-heis-seifert}, and $\torus^*=\torus-\overline D$. We also fix $\delta=4^{-n}$ and denote by $D^+\subset\torus$ the image of the open square $(\delta,1)^2$. Then $D^+$ is an open disk that contains $\overline D$, the base points of \S\ref{sec: les-heis}, and the loops $\sb_k$, and $D^+-\overline D$ is an open annulus.  In the graphical calculus of \S\ref{sec: heis-graphical}, $(\torus-D)\times S^1$ is drawn in the coordinates $\Phi_r$. In these coordinates the opposite vertical faces of the cube are identified without vertical shift.
\end{convention}

\subsection{Configuration spaces}
Let $F$ be a surface. The \emph{singular locus} of $F^n$ is defined as
$$\Delta_{F^n}=\left\{(a_1, \ldots, a_n)\in F^n ~|~ \text{ there exist } j \neq k \text{ such that } a_j= a_k  \right\}.$$
The group $\mathfrak{S}_n$ acts on $F^n$ by permuting the coordinates. The singular locus is precisely the set of points in $F^n$ with nontrivial stabilizer. Configuration spaces of points  on $F$ (and more generally, on a topological space) was first introduced in \cite{FN}.

\begin{definition} Let $F$ be a surface.
\begin{enumerate}
\item    The space  $\OO_n(F)=F^n - \Delta_{F^n}$ is called the {configuration space} of $n$ ordered points on $F$.
\item    The space  $\U_n(F)=\mathfrak{S}_n\backslash \OO_n(F)$  is called the {configuration space} of $n$ (unordered) points on $F$.
\end{enumerate}    
\end{definition}
The  fundamental group of  $\U_n(F)$ is called the \emph{Artin braid group} of $n$ points on $F$. The higher homotopy groups of both the ordered and unordered configuration spaces are trivial for almost all surfaces $F$, the argument being based on the fact that the map  $\OO_{n+1}(F)\to  \OO_n(F)$  that forgets the last point is a locally trivial fibration. This observation goes as far back as \cite{FN}; see also \cite{configsp}*{Theorem 8.3}.

\begin{theorem} \label{thm: config-Kpi1}
Let $F$ be a closed surface, not homeomorphic to $S^2$ or $\mathbb{RP}^2$, and let  $Q$ be a finite (possibly empty) subset of points. Then $\OO_n(F - Q)$ and $\U_n(F - Q)$ are $K(\pi,1)$ spaces.
\end{theorem}

\subsection{The  braid group of the torus}
The Artin $n$-braid group of the torus is $\pi_1(\U_n(\torus))$, the fundamental group of $\U_n(\torus)$. Various presentations of this group were obtained, starting with \cite{birman}*{Theorem 5, Theorem 9}. For $\pi_1(\U_n(\torus^*))$, the Artin $n$-braid group of the punctured torus, we will use the  following presentation,  obtained in  \cite{bellingeri}*{Theorem 1.1}.

\begin{proposition} 
    The fundamental group $\pi_1(\U_n(\torus^*))$ is generated by the elements $\sb_k$, $1\leq k \leq n-1$, and   $\xb_k$, $\yb_k$, $1\leq k\leq n$, that satisfy  the following relations
      \begin{subequations}\label{punctured}
        \begin{equation}\label{braid relations}
          \begin{gathered}
          \sb_{k}\sb_{j}=\sb_{j}\sb_{k}, \quad |k-j|>1,\\
          \sb_{k}\sb_{k+1}\sb_{k}=\sb_{k+1}\sb_{k}\sb_{k+1}, \quad k\geq 1,
          \end{gathered}
        \end{equation}
        \begin{equation}\label{X relations}
            \begin{gathered}
                \sb_k \xb_k \sb_k=\xb_{k+1}, \quad  k\geq 1\\
                \sb_{k}\xb_{j}=\xb_{j}\sb_{k}, \quad  j\neq k,k+1,\\
                \xb_k \xb_j=\xb_j \xb_k,\quad k,j\geq 1,
            \end{gathered}
        \end{equation}
         \begin{equation}\label{Y relations}
            \begin{gathered}
                 \sb_k \yb_{k+1} \sb_k=\yb_{k}, \quad k\geq 1\\
               	\sb_{k}\yb_{j}=\yb_{j}\sb_{k}, \quad  j\neq k,k+1,\\
                \yb_k \yb_j=\yb_j \yb_k, \quad k,j\geq 1,
            \end{gathered}
        \end{equation}
                \begin{equation}\label{XY cross relations}
            \yb_1 \sb_1 \xb_1=\sb_1\xb_1 \yb_2. 
        \end{equation}
    \end{subequations}
\end{proposition}

We remark that the elements $\sb_k$, $1\leq k \leq n-1$ and   $\xb_1$, $\yb_1$ are enough to generate $\pi_1(\U_n(\torus^*))$. The generators $a_1$, $b_1$, $\sigma_k$ in  \cite{bellingeri}*{Theorem 1.1} correspond to $\yb_1$, $\xb_1^{-1}$, $\sb_k$  in our notation. The fundamental group $\pi_1(\U_n(\torus))$ is a quotient of $\pi_1(\U_n(\torus^*))$. The presentation below was obtained in \cite{bellingeri}*{Theorem 1.2}.

\begin{proposition}\label{prop: torus}
   The fundamental group $\pi_1(\U_n(\torus))$ is generated by the elements $\sb_k$, $1\leq k \leq n-1$, and   $\xb_k$, $\yb_k$, $1\leq k\leq n$, that satisfy  the  relations \eqref{punctured} and
\begin{equation} \label{commutator relation}
\yb_1\xb_1=\sb_1\ldots \sb_{n-2}\sb_{n-1}^2\sb_{n-2}\ldots \sb_1 \xb_1 \yb_1.
 \end{equation}
\end{proposition}


\subsection{Graphical representation}\label{sec: torus}
We adopt the graphical representation of braids in the thickened torus used in \cites{birman, morton2021dahas}. The torus is represented as a square with the pairs of opposite edges identified, and the thickened torus is represented as a cube with the two pairs of vertical opposite faces identified. We color the faces that are identified so we can distinguish them as we view the thickened torus from different perspectives. When viewed from the top, the thickened torus appears in Figure \ref{top view}.

\begin{figure}[ht]
\centering
\begin{minipage}{0.33\textwidth}
  \centering
\begin{tikzpicture}[scale=0.6]
    \draw[line width=2pt, blue] (0,0)--(3,0);
    \draw[line width=2pt, red] (3,0)--(3,3);
    \draw[line width=2pt, red] (0,0)--(0,3);
    \draw[line width=2pt, blue] (0,3)--(3,3);
\end{tikzpicture}
\figcaption{Top view}\label{top view}
\end{minipage}%
\begin{minipage}{0.33\textwidth}
  \centering
\begin{tikzpicture}[scale=0.6]
    \draw[line width=2pt, red] (0,0)--(0,3);
    \draw[line width=2pt, red] (3,0)--(3,3);
    \draw[line width=2pt] (0,0)--(3,0);
    \draw[line width=2pt] (0,3)--(3,3);
\end{tikzpicture} 
\figcaption{Front view}\label{front view}
\end{minipage}%
\begin{minipage}{0.33\textwidth}
  \centering
\begin{tikzpicture}[scale=0.6]
    \draw[line width=2pt, blue] (6,0)--(6,3);
    \draw[line width=2pt, blue] (9,0)--(9,3);
    \draw[line width=2pt] (6,0)--(9,0);
    \draw[line width=2pt] (6,3)--(9,3);
\end{tikzpicture}
\figcaption{Right view}\label{right view}
\end{minipage}
\end{figure}

Note that the red faces are identified, as are the blue faces. When viewed from the front (through the front blue face), or from the right (through the right red face) the thickened torus appears as illustrated in Figure \ref{front view} and Figure \ref{right view}, respectively.

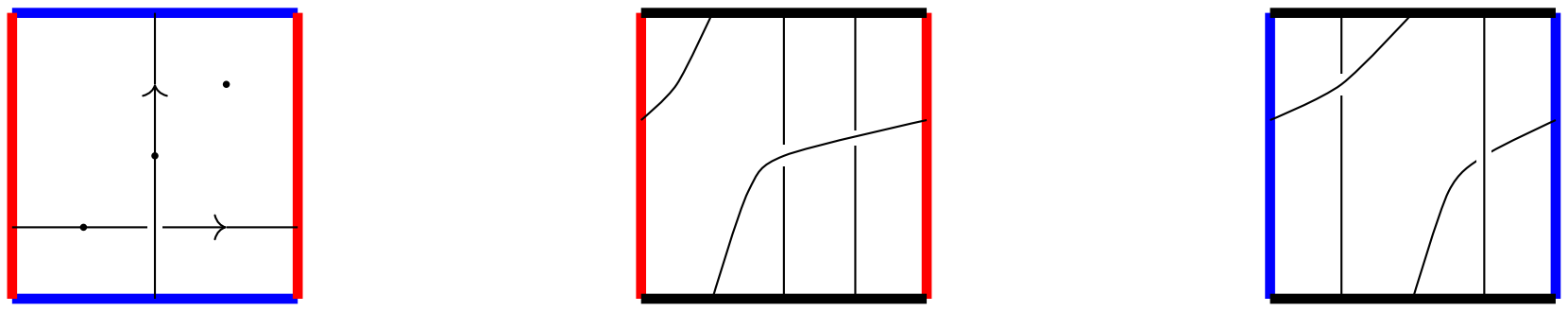
\begin{figure}[ht]
\centering
\begin{tikzpicture}[scale=0.5]
    \draw[line width=2pt, blue] (10,0)--(14,0);
    \draw[line width=2pt, blue] (10,4)--(14,4);
    \draw[line width=2pt, red] (10,0)--(10,4);
    \draw[line width=2pt, red] (14,0)--(14,4);
    \draw[->] (10, 1)--(13,1);
    \draw (13,1)--(14,1);
    \fill[white] (11.9, .9) rectangle (12.1, 1.1);    
    \draw[->] (12, 0)--(12,3);
    \draw (12,3)--(12,4);
    \draw (13,3)--(13,3);
    \node at (13,3)[circle, fill, inner sep=0.5pt]{};
    \node at (12,2)[circle, fill, inner sep=0.5pt]{};
    \node at (11,1)[circle, fill, inner sep=0.5pt]{};
\end{tikzpicture}
\hspace{2.1cm}
\begin{tikzpicture}[scale=0.5]
    \draw[line width=2pt, red] (0,0)--(0,4);
    \draw[line width=2pt, red] (4,0)--(4,4);
    \draw[line width=2pt] (0,0)-- (4,0);
    \draw[line width=2pt] (0,4)--(4,4);    
    \draw (2,0)--(2,4);
    \draw (3,0)--(3,4);
    \fill[white] (1.9, 1.85) rectangle (2.1, 2.15);
    \fill[white] (2.9, 2.15) rectangle (3.1, 2.35);
    \draw plot [smooth] coordinates {(1,0) (1.5, 1.5) (2, 2) (4, 2.5)};
    \draw plot [smooth] coordinates {(0,2.5) (.5, 3) (1, 4)};
\end{tikzpicture}
\hspace{2.1cm}
\begin{tikzpicture}[scale=0.5]
    \draw[line width=2pt, blue] (5,0)--(5,4);
    \draw[line width=2pt, blue] (9,0)--(9,4);
    \draw[line width=2pt] (5,0)--(9,0);
    \draw[line width=2pt] (5,4)--(9,4);
    \draw (6,0)--(6,4);
    \fill[white] (5.9, 2.85) rectangle (6.1, 3.15);    
    \draw plot [smooth] coordinates {(7,0) (7.5, 1.5) (8, 2) (9, 2.5)};
    \draw plot [smooth] coordinates {(5, 2.5) (6, 3) (7,4)};
    \fill[white] (7.9, 1.85) rectangle (8.1, 2.15);    
    \draw (8,0)--(8,4);
\end{tikzpicture}
\figcaption{A 3-braid in the torus}\label{braid exp}
\end{figure}

The black faces are the top and bottom of the thickened torus which are not identified. A loop  $h(t)$ in $\U_n(\torus)$ is a  braid with $n$ strands in the thickened torus; the parameter $t$ increases from bottom to top. Concatenation of loops corresponds to stacking braids in the thickened torus. Figure \ref{braid exp} illustrates an example of one braid from the three perspectives.

It is clear from this example that it is often not sufficient to view a braid from only one perspective. For example, the front perspective captures the left strand's path but makes the middle strand appear stationary. Only in the right perspective can we see the movement of the middle strand. Only considering both perspectives it becomes clear that the right strand is stationary.

The braids in the punctured torus can be represented similarly. As in \cite{morton2021dahas}, the puncture is represented as a stationary dashed strand marked with $*$ in the top view. The graphical representations of the generators $\xb_k$, $\yb_k$, and $\sb_k$ are shown in Figure \ref{xbyb gen} and Figure \ref{sb gen}. 





\begin{figure}[ht]
\centering
\begin{tikzpicture}[every node/.style={scale=.7}, scale=0.5]
    \draw[line width=2pt, blue] (10,0)--(14,0);
    \draw[line width=2pt, blue] (10,4)--(14,4);
    \draw[line width=2pt, red] (10,0)--(10,4);
    \draw[line width=2pt, red] (14,0)--(14,4);
    \draw[->] (10, 1.5)--(13,1.5);
    \draw (13,1.5)--(14,1.5);
    \node at (12.25,2.25)[circle, fill, inner sep=0.5pt]{};
    \node at (11.5, 1.5)[circle, fill, inner sep=0.5pt]{};
    \node at (11.0, 1)[circle, fill, inner sep=0.5pt]{};
    \node at (10.5,.5)[circle, fill, inner sep=0.5pt]{};

    \draw (13.0, 3.25) node[below] {$*$};
    \draw (12.5, 2.25) node[below] {$n$};
    \draw (11.75, 1.5) node[below] {$k$};
    \draw (11.25, 1) node[below] {$2$};
    \draw (10.75, .6) node[below] {$1$};
    
    \draw[white] (10,-.1) node[below]{$n$};
\end{tikzpicture}
\hspace{1cm}
\begin{tikzpicture}[every node/.style={scale=.7}, scale=0.5]
    \draw[line width=2pt, red] (0,0)--(0,4);
    \draw[line width=2pt, red] (4,0)--(4,4);
    \draw[line width=2pt] (0,0)-- (4,0);
    \draw[line width=2pt] (0,4)--(4,4);    

    \draw (2.25, 0)--(2.25,4);
    \draw[dashed] (3, 0)--(3,4);

    \fill[white] (2.15, 1.15) rectangle (2.35, 1.4);
    \fill[white] (2.9, 1.4) rectangle (3.1, 1.6);
    
    \draw plot [smooth] coordinates {(1.5,0) (1.75, 1) (3, 1.5) (4, 1.7)};
    \draw plot [smooth] coordinates {(0,1.7) (1.1, 2) (1.5,4)};
    \fill[white] (.4, 1.65) rectangle (.6, 1.85);
    \fill[white] (0.9, 2.05) rectangle (1.15, 1.75);
     \draw (.5,0)--(.5,4);
    \draw (1, 0)--(1, 4);

    \draw (.5, 0) node[below] {$1$};
    \draw (1.0, 0) node[below] {$2$};
    \draw (1.5, 0) node[below] {$k$};
    \draw (2.25, -.1) node[below] {$n$};
\end{tikzpicture}
\hspace{1cm}
\begin{tikzpicture}[every node/.style={scale=.7}, scale=0.5]
    \draw[line width=2pt, blue] (10,0)--(14,0);
    \draw[line width=2pt, blue] (10,4)--(14,4);
    \draw[line width=2pt, red] (10,0)--(10,4);
    \draw[line width=2pt, red] (14,0)--(14,4);
    \draw[->] (11.5, 0)--(11.5,3);
    \draw (11.5,3)--(11.5,4);
    \node at (12.25,2.25)[circle, fill, inner sep=0.5pt]{};
    \node at (11.5, 1.5)[circle, fill, inner sep=0.5pt]{};
    \node at (11.0, 1)[circle, fill, inner sep=0.5pt]{};
    \node at (10.5,.5)[circle, fill, inner sep=0.5pt]{};

    \draw (13.0, 3.25) node[below] {$*$};
    \draw (12.5, 2.25) node[below] {$n$};
    \draw (11.75, 1.5) node[below] {$k$};
    \draw (11.25, 1) node[below] {$2$};
    \draw (10.75, .6) node[below] {$1$};
    
    \draw[white] (10,-.1) node[below]{$n$};
\end{tikzpicture}
\hspace{1cm}
\begin{tikzpicture}[every node/.style={scale=.7}, scale=0.5]
    \draw[line width=2pt, blue] (0,0)--(0,4);
    \draw[line width=2pt, blue] (4,0)--(4,4);
    \draw[line width=2pt] (0,0)-- (4,0);
    \draw[line width=2pt] (0,4)--(4,4);

    \draw (.5,0)--(.5,4);
    \draw (1, 0)--(1, 4);
    \fill[white] (0.9, 2.2) rectangle (1.15, 1.8);
    \fill[white] (.4, 1.65) rectangle (.6, 1.85);  

    \draw plot [smooth] coordinates {(0,1.7) (1, 2) (1.5,4)};
    \draw plot [smooth] coordinates {(1.5,0) (1.75, 1) (3, 1.5) (4, 1.7)};

    \fill[white] (2.9, 1.4) rectangle (3.1, 1.6);
        \fill[white] (2.15, 1.15) rectangle (2.35, 1.4);

    \draw (2.25, 0)--(2.25,4);
    \draw[dashed] (3, 0)--(3,4);

    \draw (.5, 0) node[below] {$1$};
    \draw (1.0, 0) node[below] {$2$};
    \draw (1.5, 0) node[below] {$k$};
    \draw (2.25, -.1) node[below] {$n$};
\end{tikzpicture}

\figcaption{The generators $\xb_k$ and $\yb_k$}\label{xbyb gen}
\end{figure}

\begin{figure}[ht]
\centering
\begin{tikzpicture}[every node/.style={scale=.7}, scale=0.5]
    \draw[line width=2pt, blue] (10,0)--(14,0);
    \draw[line width=2pt, blue] (10,4)--(14,4);
    \draw[line width=2pt, red] (10,0)--(10,4);
    \draw[line width=2pt, red] (14,0)--(14,4);


\draw (11,1) arc (-90:-45:0.5) ;
\draw[->] (11.5,1.5) arc (0:-55:0.5) ;
\draw (11.5,1.5) arc (90:145:0.5) ;
\draw[->] (11,1) arc (180:125:0.5) ;


    \node at (12.25,2.25)[circle, fill, inner sep=0.5pt]{};
    \node at (11.5, 1.5)[circle, fill, inner sep=0.5pt]{};
    \node at (11.0, 1)[circle, fill, inner sep=0.5pt]{};
    \node at (10.5,.5)[circle, fill, inner sep=0.5pt]{};

    \draw (13.0, 3.25) node[below] {$*$};
    \draw (12.5, 2.25) node[below] {$n$};
    \draw (11.25, 1) node[below] {$k$};
    \draw (10.75, .6) node[below] {$1$};
    
    \draw[white] (10,-.1) node[below]{$n$};
\end{tikzpicture}
\hspace{2.1cm}
\begin{tikzpicture}[every node/.style={scale=.7}, scale=0.5]
    \draw[line width=2pt, red] (0,0)--(0,4);
    \draw[line width=2pt, red] (4,0)--(4,4);
    \draw[line width=2pt] (0,0)-- (4,0);
    \draw[line width=2pt] (0,4)--(4,4);    
    \draw (.5,0)--(.5,4);
    \draw (2.25, 0)--(2.25,4);
    \draw[dashed] (3, 0)--(3,4);

    \draw plot [smooth] coordinates {(1, 0) (1,1) (1.25, 1.5) (1.5, 2) (1.5,4)};
    \fill[white] (1.15, 1.2) rectangle (1.35, 1.8);
    \draw plot [smooth] coordinates {(1.5,0) (1.5, 1) (1.25, 1.5) (1,2) (1,4)};

    \draw (.5, 0) node[below] {$1$};
    \draw (1.0, 0) node[below] {$k$};
    \draw (2.25, -.1) node[below] {$n$};
\end{tikzpicture}
\hspace{2.1cm}
\begin{tikzpicture}[every node/.style={scale=.7}, scale=0.5]
    \draw[line width=2pt, blue] (0,0)--(0,4);
    \draw[line width=2pt, blue] (4,0)--(4,4);
    \draw[line width=2pt] (0,0)-- (4,0);
    \draw[line width=2pt] (0,4)--(4,4);    
    \draw (.5,0)--(.5,4);
    \draw (2.25, 0)--(2.25,4);
    \draw[dashed] (3, 0)--(3,4);

    \draw plot [smooth] coordinates {(1, 0) (1,1) (1.25, 1.5) (1.5, 2) (1.5,4)};
    \fill[white] (1.15, 1.2) rectangle (1.35, 1.8);
    \draw plot [smooth] coordinates {(1.5,0) (1.5, 1) (1.25, 1.5) (1,2) (1,4)};

    \draw (.5, 0) node[below] {$1$};
    \draw (1.0, 0) node[below] {$k$};
    \draw (2.25, -.1) node[below] {$n$};
\end{tikzpicture}
\figcaption{The generator $\sb_k$}\label{sb gen}
\end{figure}

\subsection{The braid MS-skein algebra} Morton and Samuelson introduced and studied in \cite{morton2021dahas} a quotient of the group algebra $\mathbb{C}[s^{\pm 1}, c^{\pm 1}][\pi_1(\U_n(\torus^*))]$ which will be referred to as the $n$-braid MS-skein algebra, denoted by $\BSk_n^{\MS}(\torus^*)$. This algebra is the quotient of $\mathbb{C}[s^{\pm 1}, c^{\pm 1}][\pi_1(\U_n(\torus^*))]$ by the ideal generated by the local relations in Figures \ref{homfly skein} and \ref{MS skein}.

\begin{figure}[ht]
\centering
\begin{minipage}{0.5\textwidth}
\hspace{1cm}     
 \begin{tikzpicture}
           
           \draw[->] (-.5,-.5)--(.5,.5);
           \fill[white]{(-.1,-.1) rectangle (.1,.1)};	             
	  \draw[->] (.5, -.5) -- ( -.5, .5);

	  \draw (1, 0) node {$-$};
	  
         \draw[->] (2.5,-.5)--(1.5,.5);
	 \fill[white]{(1.9,-.1) rectangle (2.1,.1)};
          \draw[->] (1.5, -.5) -- (2.5, .5);

           \draw (3.5, 0) node {$=(s-s^{-1})$};
           \draw[->] plot [smooth] coordinates {(4.5,-.5) (4.9, 0) (4.5, .5)};
           \draw[->] plot [smooth] coordinates {(5.5,-.5) (5.15, 0) (5.5, .5)};
       \end{tikzpicture}
       \figcaption{HOMFLY skein relation}\label{homfly skein}
\end{minipage}%
\begin{minipage}{0.5\textwidth}
  \centering       
\begin{tikzpicture}[scale=0.75]
                  \draw[dashed, ->] (1,-0.85) --(1,0.5);
                  \fill[white]{(.9, -.3) rectangle (1.1, .0)};
                  \draw [->] (.25, -0.85) -- ( 1.75, 0.5);
                  \draw (2, 0) node {$=c^{-1}$};
                  \draw [->] (2.25, -0.85) -- ( 3.75, 0.5);
                  \fill[white]{(2.9, -.3) rectangle (3.1, .0)};
                  \draw[dashed, ->] (3,-0.85) --(3,0.5);

                 \draw[dashed, ->] (6,-0.85) --(6,0.5);
                  \fill[white]{(5.9, -.3) rectangle (6.1, .0)};
                  \draw [->] (6.75, -0.85) -- ( 5.25, 0.5);
                  \draw (7, 0) node {$=c$};
                  \draw [->] (8.95, -0.85) -- ( 7.45, 0.5);
                  \fill[white]{(8.1, -.3) rectangle (8.3, .0)};
                  \draw[dashed, ->] (8.2,-0.85) --(8.2,0.5);
              \end{tikzpicture}
                           \figcaption{MS local relation}\label{MS skein}
\end{minipage}
\end{figure}
We emphasize that the two relations in Figure \ref{MS skein} are in fact equivalent. The relation in Figure \ref{homfly skein} is known as the HOMFLY skein relation. The relation in Figure \ref{MS skein} was introduced in \cite{morton2021dahas}*{Definition 3.1}; it is not a skein-type relation, we will refer to it as the MS local relation. We record the algebraic presentation of $\BSk_n^{\MS}(\torus^*)$ from \cite{morton2021dahas}*{Theorem 3.5}.

\begin{theorem}
    The algebra $\BSk^{\MS}_n(\torus^*)$ is generated by the elements $\sb_k$, $1\leq k \leq n-1$, and   $\xb_k$, $\yb_k$, $1\leq k\leq n$, that satisfy  the  relations \eqref{punctured}, and  
        \begin{equation}
            (\sb_k-s)(\sb_k+s^{-1})=1, \quad 1\leq k\leq n-1,
        \end{equation}
        \begin{equation}
            \yb_1 \xb_1 =c \sb_1\sb_2\cdots \sb_{n-1}^2\cdots \sb_2 \sb_1 \xb_1 \yb_1.
        \end{equation}
\end{theorem}
The generators $x_k$, $y_k$, $\sigma^{-1}_k$ and the parameters $c^{-2}$, $s^{-1}$ in  \cite{morton2021dahas}*{Theorem 3.5} correspond to $\xb_k$, $\yb_k$, $\sb_k$ and $c$, $s$ in our notation. The reason for replacing $c^{-2}$ with $c$ is the fact that all the objects and the results in \cite{morton2021dahas} depend only on $c^2$. 
\subsection{The DAHA of type \texorpdfstring{$\GL_n$}{GLn} } 
We record the relationship between the double affine Hecke algebra of type $\GL_n$ and the $n$-braid MS-skein algebra of the punctured torus. The double affine Hecke algebras (DAHA) were first introduced, in greater generality, by Cherednik \cite{Ch}. Under one of the possible sets of conventions, the definition of the DAHA of type $\GL_n$ can be found, for example, in \cite{Ch-book}*{\S3.7}. The presentation in Definition \ref{def: GL-DAHA} follows \cite{SV}*{\S2.1}; the only difference is that the parameter $t^{1/2}$ in \cite{SV} corresponds to $t^{-1}$  in our notation. We start with the definition of the underlying double affine braid group. Theorem \ref{cor: pi1-gauge} shows that this group is indeed the fundamental group of a configuration space.

\begin{definition}\label{def: GL-daag}
The double affine braid group $\A^{n}$, $n\geq 1$, of type $\GL_n$ is the group generated by the elements $T_k$, $1\leq k\leq n-1$, $X_k$, $Y_k$, $1\leq k\leq n$, and $q$, that satisfy the following relations
    \begin{subequations}\label{daag rels}
        \begin{equation}\label{daag braid relations}
          \begin{gathered}
          T_{i}T_{j}=T_{j}T_{i}, \quad |i-j|>1,\\
          T_{i}T_{i+1}T_{i}=T_{i+1}T_{i}T_{i+1}, \quad i\geq 1,
          \end{gathered}
        \end{equation}
        \begin{equation}\label{daag X relations}
            \begin{gathered}
                T_i X_i T_i=X_{i+1}, \quad  i\geq 1\\
                T_{i}X_{j}=X_{j}T_{i}, \quad  j\neq i,i+1,\\
                X_i X_j=X_j X_i,\quad i,j\geq 1,
            \end{gathered}
        \end{equation}
         \begin{equation}\label{daag Y relations}
            \begin{gathered}
                 T_i Y_{i+1} T_i=Y_{i}, \quad i\geq 1\\
               	T_{i}Y_{j}=Y_{j}T_{i}, \quad  j\neq i,i+1,\\
                Y_i Y_j=Y_j Y_i, \quad i,j\geq 1,
            \end{gathered}
        \end{equation}
                \begin{equation}\label{daag XY cross relations}
            Y_1 T_1 X_1=T_1X_1 Y_2,
        \end{equation}
         \begin{equation}\label{daag bracket}
            Y_1X_1 \cdots X_n=q X_1 \cdots X_nY_1,
        \end{equation}
              \begin{equation}\label{daag central}
            q \text{ is central.}
        \end{equation}
    \end{subequations}
\end{definition}
We remark that $\A^1$ is generated only by $X_1$, $Y_1$, $q$, which satisfy the relations \eqref{daag bracket} and \eqref{daag central}.

\begin{definition}\label{def: GL-DAHA}
The double affine Hecke algebra $\H^n_{q,t}$, $n\geq 1$,  of type $\GL_n$   is the quotient of  the group algebra $\C[t^{\pm 1}][\A^n]$ by the ideal generated by the quadratic relations
    \begin{equation}\label{quadratic}
                (T_i-t)(T_i+t^{-1})=0, \quad 1\leq i\leq n-1.
    \end{equation}
\end{definition}
The algebra  $\H^1_{q,t}$ is simply the group algebra $\C[t^{\pm 1}][\A^1]$; the algebra  $\C[\A^1]$ is called the \emph{quantum torus}.
The connection between the $n$-braid MS-skein algebra of the punctured torus and the DAHA of type $\GL_n$ was established in  \cite{morton2021dahas}*{Theorem 3.7}.

\begin{theorem}
The map sending the generators $\sb_k$ to $T_k$, $1\leq k\leq n-1$,  and $\xb_k$, $\yb_k$ to $X_k$, $Y_k$, $1\leq k\leq n$, and the parameters $c$, $s$ to $q$, $t$ extends to an $\C$-algebra isomorphism
    $\BSk^{\MS}_n(\torus^*)\to \H^n_{q,t}$. 
    \end{theorem}

We also consider  extensions, $\A^n_r$ and $\H^n_{r, q,t}$, of $\A^n$ and $\H^n_{q,t}$, respectively,  by adding a central $r$-th root of $q$, which we formally define as follows.
\begin{definition}\label{def: GL-daag/daha-r}
For $n,r\geq 1$, the  group $\A^{n}_r$  is the group generated by the elements $T_k$, $1\leq k\leq n-1$, $X_k$, $Y_k$, $1\leq k\leq n$, and $q$, that satisfy the relations \eqref{daag rels} with \eqref{daag bracket} replaced by 
    \begin{equation}\label{daag-r bracket}
  Y_1X_1 \cdots X_n=q^r X_1 \cdots X_nY_1.
    \end{equation}
The algebra $\H^n_{r, q,t}$ is the quotient of  the group algebra $\C[t^{\pm 1}][\A^n_r]$ be the ideal generated by the quadratic relations \eqref{quadratic}.  
\end{definition}


\section{The configuration space of points on the  \texorpdfstring{$r$-}~Heisenberg manifold}\label{sec: heis-config}

\subsection{} Denote by $\pi:\heis_r\to \torus$ the fibration described in \S\ref{sec: heis}. The $r$-Heisenberg manifold is 3-dimensional. In this case we define the singular locus of $\heis_r^n$ as
\begin{equation}
\Delta_{\heis_r^n}=\left\{\left(h_1, \dots, h_n\right)\in\heis_r^n~ \vert ~ (\pi(h_1),\dots,\pi(h_n))\in \Delta_{\torus^n} \right\}.
\end{equation}
Points of $\heis_r^n$ not in the singular locus will be called regular points.
\begin{definition}
The configuration space of $n$ \emph{ordered  points} on $\heis_r$ is defined as
$\OO_n(\heis_r)=\heis_r^n - \Delta_{\heis_r^n}.$
\end{definition}
There is a free, proper $(S^1)^n$ action on $\OO_n(\heis_r)$ given by
$$(s_1, \ldots, s_n) \cdot ([x_1, y_1; z_1],\ldots, [x_n,y_n;z_n])=([x_1, y_1; z_1+s_1],\ldots, [x_n, y_n; z_n+s_n]).$$
Therefore, the canonical map 
$$
\pi_{(S^1)^n}: \OO_n(\heis_r)\to \OO_n(\torus), \quad \left(h_1, \dots, h_n\right)\mapsto (\pi(h_1),\dots,\pi(h_n)),
$$ 
is a $(S^1)^n$-principal bundle. The configuration spaces $\OO_n(\heis_r)$ are particular examples of  equivariant configurations spaces, as defined in \cite{XM}*{\S 2.2}.

\subsection{}

The permutation action of $\mathfrak{S}_n$ on $\OO_n(\heis_r)$ is free and properly discontinuous. Therefore, the corresponding space of regular orbits is a manifold.
\begin{definition}
    The configuration space of $n$ points on $\heis_r$ is defined as
    $\U_n(\heis_r)={\mathfrak{S}_n}\backslash \OO_n(\heis_r).$
\end{definition}
The canonical map $$\pi_{\mathfrak{S}_n}: \OO_n(\heis_r)\to \U_n({\heis_r}),$$ is a $\mathfrak{S}_n$-principal bundle. We denote by $p_{\mathfrak{S}_n}: \OO_n(\torus) \to \U_n(\torus)$ the canonical map, which is a $\mathfrak{S}_n$-principal bundle. 

\subsection{} \label{sec: les-heis}
The composition $\OO_n(\heis_r)\xrightarrow[]{\pi_{(S^1)^n}} \OO_n(\torus) \xrightarrow[]{p_{\mathfrak{S}_n}} \U_n(\torus) $ is a $\mathfrak{S}_n\ltimes (S^1)^n$-principal bundle. Therefore, using the notation of \S\ref{sec: pb}, we have the following commutative diagram
\begin{equation}\label{eq: comm-1}
\begin{tikzcd}
\OO_n(\heis_r) \arrow[r, "\pi_{\mathfrak{S}_n}"] \arrow[d,"\pi_{(S^1)^n}"] & \U_n(\heis_r) \arrow[d, "p_{(S^1)^n}"]\\
\OO_n(\torus) \arrow[r, "p_{\mathfrak{S}_n}"] & \U_n(\torus)
\end{tikzcd}
\end{equation}
As a direct application of Proposition \ref{prop: fibration} we obtain the following.
\begin{corollary}\label{cor: fibration}
 The map $p_{(S^1)^n}: \U_n(\heis_r)\to \U_n(\torus)$ is a $(S^1)^n$-fibration. In particular there is a long exact sequence of homotopy groups
 $$\cdots \to \pi_{k+1}(\U_n(\torus)) \to \pi_k((S^1)^n) \to \pi_k(\U_n(\heis_r)) \to \pi_k(\U_n(\torus)) \to \cdots \to \pi_1(\U_n(\torus)) \to 1.$$
\end{corollary}
The base points are fixed as follows. The base point of $(S^1)^n=(\R/\Z)^n$ is the identity element. For $n\geq2$ and $1 \leq k \leq n-1$, denote $u_k=\left(\frac{1}{4}\right)^{n-k}$, and $u_n=1-\sum_{k=1}^{n-1}u_k$; for $n=1$, set $u_1=\frac12$. We set the base point of $\U_n(\heis_r)$ to be $[[u_1, u_1; 0], \ldots, [u_n, u_n;0]]$ and the base point of $\U_n(\torus)$ to be $[[u_1, u_1],\ldots, [u_n, u_n]]$.

By Corollary \ref{cor: Kpi1}(i) we obtain the following.
\begin{corollary}\label{cor: Kpi1-heis}
    The regular orbit space $\U_n(\heis_r)$ is $K(\pi, 1)$.
\end{corollary}
\subsection{} \label{sec: heis-graphical}
Before giving a presentation of $\pi_1(\U_n(\heis_r))$ let us discuss a graphical representation of loops in $\heis_r$. By the proof of Proposition \ref{prop-heis-seifert}, $\heis_r$ is obtained by gluing the trivial fibrations $\Psi$ over $\overline D$ and $\Phi_r$ over $\torus-D$ along $\partial D\times S^1$ by the map $\Omega_r$. As in \S\ref{sec: seifert}, let $\mathbf{q}=\partial D\times\{1\}$ (oriented as $-\partial (\torus - D)$),  $\mathbf{h}=\{1\}\times S^1$, and $\mathbf{m}=\partial D\times \{1\}$, $\boldsymbol{\ell}=\{1\}\times S^1$, the meridian and longitude of the solid torus $T=\overline{D}\times S^1$.  The gluing map identifies $\mathbf{m}$ with $\mathbf{q}+r\mathbf{h}$, and $\boldsymbol{\ell}$ with $\mathbf{h}$, in the homology of $\partial T$. We use Convention \ref{conv: D}.

As in \S\ref{sec: torus} we represent the torus as a square with the pairs of opposite edges identified, and the thickened torus as a cube with the two pairs of vertical opposite faces identified. We follow all the convention of \S\ref{sec: torus} with respect to the coloring of the faces of the cube. The torus $\partial D\times S^1$ is drawn using dotted lines. From the top view, $\partial D\times S^1$ is visible as a small circle, as in Figures \ref{fig:topcount} and \ref{fig:topclock}; from the front or right views, $\partial D\times S^1$ is visible as a thin cylinder, as in Figures  \ref{fig:frontcount}  and \ref{fig:frontclock}.
 \begin{figure}[ht]
 \centering
 \begin{minipage}{0.45\textwidth}
 \centering
    \begin{tikzpicture}[every node/.style={scale=.7}, scale=0.5]
    \draw[line width=2pt, blue] (10,0)--(14,0);
    \draw[line width=2pt, blue] (10,4)--(14,4);
    \draw[line width=2pt, red] (10,0)--(10,4);
    \draw[line width=2pt, red] (14,0)--(14,4);
    \draw[dotted] (13, 3) circle (0.25);
    \node at (12, 2)[circle, fill, inner sep=0.8pt]{};
   \draw plot [smooth] coordinates {(12, 2) (12.5, 2.25) (13.5, 2.75) (13.6, 3.6) (12.75, 3.5) (12, 2)};
   \draw[->] plot [smooth] coordinates {(12, 2) (12.5, 2.25)};
    \node at (14.5, 2) {$\simeq$};
    \draw[line width=2pt, blue] (15,0)--(19,0);
    \draw[line width=2pt, blue] (15,4)--(19,4);
    \draw[line width=2pt, red] (15,0)--(15,4);
    \draw[line width=2pt, red] (19,0)--(19,4);
    \draw[dotted] (18, 3) circle (0.25);
    \node at (17, 2)[circle, fill, inner sep=0.8pt]{};
    \draw[->] (17,2) arc (-135:45:0.3) ;
    \draw (17.424,2.424) arc (45:225 :0.3) ;
    \filldraw[white] (17.05, 2.45) circle (2.5pt);
    \draw (17.05,2.45) circle [radius=3pt];
    \draw (17,2.5) node[anchor=east]  {$\underline{\scriptscriptstyle{r}}$};
\end{tikzpicture}
\figcaption{Counter-clockwise \hphantom{~}  loop, top view}\label{fig:topcount}
\end{minipage}
\begin{minipage}{0.45\textwidth}
    \centering
    \begin{tikzpicture}[every node/.style={scale=.7}, scale=0.5]
    \draw[line width=2pt] (10,0)--(14,0);
    \draw[line width=2pt] (10,4)--(14,4);
    \draw[line width=2pt, red] (10,0)--(10,4);
    \draw[line width=2pt, red] (14,0)--(14,4);
    \draw[dotted] (12.75, 0)--(12.75, 4);
    \draw[dotted] (13.25, 0)--(13.25, 4);
    \draw plot [smooth] coordinates {(12, 0) (13.75, 2) (13.25, 3)};
    \draw[dotted] plot [smooth] coordinates {(13.25, 3) (12.75, 3.45)};
    \draw plot [smooth] coordinates {(12.75, 3.45) (12, 4)};
    \node at (14.5, 2) {$\simeq$};
    \draw[line width=2pt] (15,0)--(19,0);
    \draw[line width=2pt] (15,4)--(19,4);
    \draw[line width=2pt, red] (15,0)--(15,4);
    \draw[line width=2pt, red] (19,0)--(19,4);
    \draw[dotted] (17.75, 0)--(17.75, 4);
    \draw[dotted] (18.25, 0)--(18.25, 4);
    \draw plot [smooth] coordinates {(17, 0) (17.5, 2) (17, 4)};
    \filldraw (17.5, 2) circle (3pt);
    \filldraw[white] (17.5, 2) circle (2.5pt);
    \draw[font=\small] (17.45,2) node[anchor=east] {$\underline{\scriptscriptstyle{r}}$}; 
\end{tikzpicture}
    \figcaption{Counter-clockwise loop, front view\hfill} \label{fig:frontcount}
\end{minipage}
\end{figure}

We draw loops and braids in $\heis_r$ by representing them in the thickened torus trivially fibered over $D$ and $\torus - \overline{D}$. The vertical fiber  $S^1$  is not pictured, but the vertical component on any loop is recorded by marking the path with a black (for movement in the positive direction of $S^1$) or white bead (for movement in the negative direction), together with an underlined number (to distinguish it from numerical labels of points) that records the absolute value of the winding number. 
 \begin{figure}[ht]
 \centering
 \begin{minipage}{0.45\textwidth}
 \centering
    \begin{tikzpicture}[every node/.style={scale=.7}, scale=0.5]
    \draw[line width=2pt, blue] (10,0)--(14,0);
    \draw[line width=2pt, blue] (10,4)--(14,4);
    \draw[line width=2pt, red] (10,0)--(10,4);
    \draw[line width=2pt, red] (14,0)--(14,4);
    \draw[dotted] (13, 3) circle (0.25);
    \node at (12, 2)[circle, fill, inner sep=0.8pt]{};
     \draw plot [smooth] coordinates {(12, 2) (12.5, 2.25) (13.5, 2.75) (13.6, 3.6) (12.75, 3.5) (12, 2)};
   \draw[-<] plot [smooth] coordinates {(12, 2) (12.5, 2.25)};
    \node at (14.5, 2) {$\simeq$};
    \draw[line width=2pt, blue] (15,0)--(19,0);
    \draw[line width=2pt, blue] (15,4)--(19,4);
    \draw[line width=2pt, red] (15,0)--(15,4);
    \draw[line width=2pt, red] (19,0)--(19,4);
    
 \draw[dotted] (18, 3) circle (0.25);
    \node at (17, 2)[circle, fill, inner sep=0.8pt]{};
    \draw (17,2) arc (-135:45:0.3) ;
   \draw[-<] (17,2) arc (-135:45:0.3) ;
    \draw (17.424,2.424) arc (45:225 :0.3);
    \filldraw[black] (17.05,2.45) circle [radius=3pt];
    \draw (17,2.5) node[anchor=east]  {$\underline{\scriptscriptstyle{r}}$};
\end{tikzpicture}
    \figcaption{Clockwise loop, \hphantom{~} top view} \label{fig:topclock}
\end{minipage}    
 \begin{minipage}{0.45\textwidth}
 \centering
    \begin{tikzpicture}[every node/.style={scale=.7}, scale=0.5]
    \centering
    \draw[line width=2pt] (10,0)--(14,0);
    \draw[line width=2pt] (10,4)--(14,4);
    \draw[line width=2pt, red] (10,0)--(10,4);
    \draw[line width=2pt, red] (14,0)--(14,4);

    \draw[dotted] (12.75, 0)--(12.75, 4);
    \draw[dotted] (13.25, 0)--(13.25, 4);

    \draw plot [smooth] coordinates {(12, 0) (12.75,.75)};
    \draw[dotted] plot [smooth] coordinates {(12.75, .75) (13.25, 1.5)};
    \draw plot [smooth] coordinates {(13.25, 1.5) (13.5, 2) (13.25, 2.75) (12, 4)};

    \node at (14.5, 2) {$\simeq$};

    \draw[line width=2pt] (15,0)--(19,0);
    \draw[line width=2pt] (15,4)--(19,4);
    \draw[line width=2pt, red] (15,0)--(15,4);
    \draw[line width=2pt, red] (19,0)--(19,4);

    \draw[dotted] (17.75, 0)--(17.75, 4);
    \draw[dotted] (18.25, 0)--(18.25, 4);

    \draw plot [smooth] coordinates {(17, 0) (17.5, 2) (17, 4)};

    \filldraw (17.5, 2) circle (3pt);
    \draw[font=\small] (17.45,2) node[anchor=east] {$\underline{\scriptscriptstyle{r}}$}; 
\end{tikzpicture}
    \figcaption{Clockwise loop, \hphantom{~} front view}
    \label{fig:frontclock}
 \end{minipage}
 \end{figure}   
 
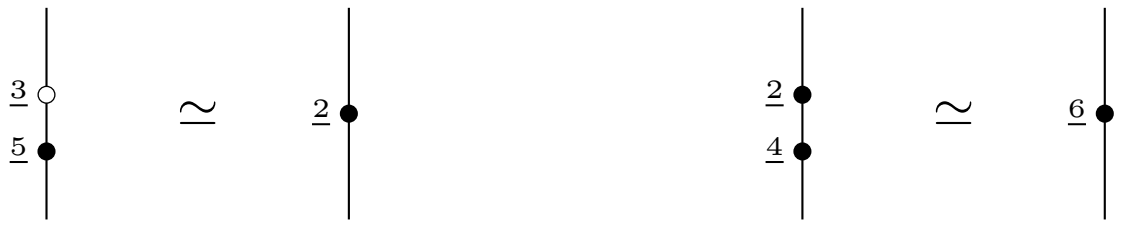
\begin{figure}
 \centering
    \begin{tikzpicture}[scale=0.5]
        \draw (0,-1.4)--(0,1.4);
        \filldraw (0, -.5) circle (3pt);
        \draw[font=\small] (0,-.5) node[left] {$\underline{\scriptscriptstyle{5}}$}; 

        \draw (0,.25) circle (3pt);
        \filldraw[white] (0,.25) circle (2.5pt);
        \draw[font=\small] (0,.25) node[left] {$\underline{\scriptscriptstyle{3}}$};

        \node at (2,0) {$\simeq$};

        \draw (4,-1.4)--(4,1.4);

        \filldraw (4, 0) circle (3pt);
        \draw[font=\small] (4,0) node[left] {$\underline{\scriptscriptstyle{2}}$};

        \draw (10,-1.4)--(10,1.4);
        \filldraw (10, -.5) circle (3pt);
        \draw[font=\small] (10,-.5) node[left] {$\underline{\scriptscriptstyle{4}}$}; 

        \draw (10,.25) circle (3pt);
        \filldraw[black] (10,.25) circle (2.5pt);
        \draw[font=\small] (10,.25) node[left] {$\underline{\scriptscriptstyle{2}}$};

        \node at (12,0) {$\simeq$};

        \draw (14,-1.4)--(14,1.4);

        \filldraw (14, 0) circle (3pt);
        \draw[font=\small] (14,0) node[left] {$\underline{\scriptscriptstyle{6}}$}; 
    \end{tikzpicture}
    \figcaption{Bead arithmetic} \label{fig:bead-cancel}
\end{figure}

 If the absolute value of the winding number is $1$, we drop it from the notation. A path with homotopically trivial $S^1$ component will have no bead decorations. There is one important caveat regarding the homotopy deformations of loops in this graphical representation. When a loop is deformed through $\partial D\times S^1$, the change in the local trivialization affects its vertical component, depending on its orientation, as indicated in Figures \ref{fig:topcount}, \ref{fig:frontcount}, \ref{fig:topclock}, and \ref{fig:frontclock}. In Figure \ref{fig:bead-cancel} we illustrate the bookkeeping of bead decorations.

\subsection{} 
A presentation of the fundamental group of $\U_n(\heis_r)$ is described as follows.

\begin{theorem}\label{thm: pi1-heis}
The fundamental group $\pi_1(\U_n(\heis_r))$ is the group generated by the elements  $\sigma_k$, $1\leq k \leq {n-1}$ and  $x_k, y_k, c_k$, $1\leq k \leq {n}$, that satisfy the  relations \eqref{punctured} and

\begin{subequations}\label{eq: heis relations}
      \begin{equation}\label{heis commutator}
            y_1 x_1 = c_1^{r} \sigma_1\sigma_2\cdots \sigma_{n-1}^2\cdots \sigma_2 \sigma_1 x_1 y_1,
        \end{equation}
     \begin{equation}\label{c-comm relations-1}
    c_kc_j=c_j c_k, \quad j,k\geq 1,
    \end{equation}
         \begin{equation}\label{c-comm relations-2}
    c_k x_j= x_j c_k,\quad c_k y_j = y_j c_k, \quad j,k\geq 1,
    \end{equation}
    \begin{equation}\label{c-sigma relations}
            \begin{gathered}
	\sigma_k c_k =c_{k+1}\sigma_k,\qquad \sigma_k c_{k+1} =c_k\sigma_k,\qquad 1\leq k\leq n-1,\\
	\sigma_k c_j=c_j\sigma_k,\qquad j\neq k,k+1.
            \end{gathered}
        \end{equation}
\end{subequations}
\end{theorem}
\begin{proof}
Paths are concatenated from left to right. Let $p=p_{(S^1)^n}:\U_n(\heis_r)\to\U_n(\torus)$. Since $\U_n(\torus)$ is aspherical, the long exact sequence of Corollary \ref{cor: fibration} collapses to
$$
1\to\pi_1((S^1)^n)\to\pi_1(\U_n(\heis_r))\xrightarrow{~p_*~}\pi_1(\U_n(\torus))\to1 .
$$
We use Theorem \ref{thm: presentation} and the notation set up in \S\ref{sec: presentation} to derive  a presentation of $\pi_1(\U_n(\heis_r))$. For $\pi_1(\U_n(\torus))$ we use the presentation of Proposition \ref{prop: torus}. For the kernel we use
$$
\pi_1((S^1)^n)=\langle c_1,\dots,c_n~|~[c_j,c_k]=1,~1\leq j,k\leq n\rangle,
$$
where $c_k$ is the class of the loop $c_k(t)=[[u_1,u_1;0],\dots,[u_k,u_k;t],\dots,[u_n,u_n;0]]$ in the fiber above the base point. The relations \eqref{c-comm relations-1} are therefore inherited.

We use Convention \ref{conv: D}. The loops $\xb_k$, $\yb_k$, $\sb_k$ lie in $\U_n(\torus^*)$, and \eqref{punctured} is a presentation of $\pi_1(\U_n(\torus^*))$ in these generators; the same presentation holds for $\pi_1(\U_n(\torus-D))$. The section $\eta$ induces a continuous map
$$
\eta^{(n)}:\U_n(\torus-D)\to\U_n(\heis_r),\qquad [p_1,\dots,p_n]\mapsto[\eta(p_1),\dots,\eta(p_n)].
$$
The composition $p\circ \eta^{(n)}$ is the inclusion $\U_n(\torus-D)\subset\U_n(\torus)$, and $\eta^{(n)}$ preserves the base points by \eqref{eq: s-canonical}. Let $x_k$, $y_k$, $\sigma_k$ be the classes of $\eta^{(n)} \circ\xb_k$, $\eta^{(n)} \circ\yb_k$, $\eta^{(n)} \circ\sb_k$. These are lifts of $\xb_k$, $\yb_k$, $\sb_k$, and by \eqref{eq: section} and \eqref{eq: s-canonical} they are represented by
\begin{subequations}
\begin{equation}
x_k(t)=[[u_1, u_1; 0],\dots, [u_k+t, u_k;0],\dots, [u_n, u_n;0]],
\end{equation}
\begin{equation}
y_k(t)=\begin{cases}
[[u_1, u_1; 0],\dots ,[u_k, u_k+t;\, ru_k\rho(u_k+t)],\dots, [u_n, u_n;0]], & 0\leq t\leq 1-u_k,\\
[[u_1, u_1; 0],\dots ,[u_k, u_k+t-1;\, 0],\dots, [u_n, u_n;0]], & 1-u_k\leq t\leq 1,
\end{cases}
\end{equation}
\begin{equation}
\sigma_k(t)=\begin{cases}
[.., [u_k, u_k-2t(u_k-u_{k+1}) ; 0], [u_{k+1}, u_{k+1}+2t(u_k-u_{k+1}); 0],..], & 0 \leq t \leq \frac{1}{2}, \\
[.., [u_k+ (1-2t)(u_k-u_{k+1}), u_{k+1};0], [u_{k+1}-(1-2t)(u_{k}-u_{k+1}), u_k;0],..],& \frac{1}{2} \leq t \leq 1.
\end{cases}
\end{equation}
\end{subequations}

By Theorem \ref{thm: presentation}, a set of generators for $\pi_1(\U_n(\heis_r))$ is $c_k, x_k, y_k$, $1\leq k\leq n$, and $\sigma_k$, $1\leq k\leq n-1$. Next, we record the set of relations, as specified by Theorem \ref{thm: presentation}. 

Since $\eta^{(n)}_*$ is a group morphism, every relation \eqref{punctured} satisfied by $\xb_k$, $\yb_k$, $\sb_k$ in $\pi_1(\U_n(\torus-D))$ is also satisfied by $x_k$, $y_k$, $\sigma_k$ in $\pi_1(\U_n(\heis_r))$. In the notation of \eqref{eq: r}, $w_{\tt r}=1$ for these relations.

Let $g$ be a loop in $\U_n(\heis_r)$ at the base point, and let $\tilde g=(\tilde g_1,\dots,\tilde g_n)$ be its lift to $\OO_n(\heis_r)$ starting at $([u_1,u_1;0],\dots,[u_n,u_n;0])$. Then $\tilde g_j(1)=[u_{\pi(j)},u_{\pi(j)};0]$ for a permutation $\pi=\pi_g\in\mathfrak S_n$. For $1\leq j\leq n$, consider
$$
F_j:[0,1]^2\to\U_n(\heis_r),\qquad F_j(t,\theta)=[\tilde g_1(t),\dots,\theta\cdot\tilde g_j(t),\dots,\tilde g_n(t)],
$$
where $\theta\cdot[x,y;z]=[x,y;z+\theta]$. Then $F_j(t,0)=F_j(t,1)=g(t)$, $F_j(0,\theta)=c_j(\theta)$, and $F_j(1,\theta)=c_{\pi(j)}(\theta)$. Hence
\begin{equation}\label{eq: slide}
c_j\, g=g\, c_{\pi_g(j)}\qquad\text{in } \pi_1(\U_n(\heis_r)),
\end{equation}
which is equivalent to $g\,c_i\,g^{-1}=c_{\pi_g^{-1}(i)}$, a relation of type \eqref{eq: t}. For $g=x_k$ and $g=y_k$ the permutation is trivial, which gives \eqref{c-comm relations-2}. For $g=\sigma_k$ it is the transposition $(k,k+1)$, which gives \eqref{c-sigma relations}; this is illustrated in Figure \ref{fig: relation-2}. The same argument applies to any path along which no two points are exchanged. It shows that sliding a vertical loop along such a path does not change its label.

\begin{figure}[ht]
\begin{tikzpicture}[every node/.style={scale=.7}, scale=0.5]
    \draw[line width=2pt, red] (0,0)--(0,4);
    \draw[line width=2pt, red] (4,0)--(4,4);
    \draw[line width=2pt] (0,0)-- (4,0);
    \draw[line width=2pt] (0,4)--(4,4);    
    \draw (.5,0)--(.5,4);
    \draw (2.25, 0)--(2.25,4);
    \draw[dotted] (3, 0)--(3,4);
  \draw[dotted] (3.5, 0)--(3.5,4);

    \draw plot [smooth] coordinates {(1, 0) (1,1) (1.25, 1.5) (1.5, 2) (1.5,4)};
    \fill[white] (1.15, 1.2) rectangle (1.35, 1.8);
    \draw plot [smooth] coordinates {(1.5,0) (1.5, 1) (1.25, 1.5) (1,2) (1,4)};
    \filldraw[black] (1,3.5) circle (3pt);

    \draw (.5, 0) node[below] {$1$};
    \draw (1.0, 0) node[below] {$k$};
    \draw (2.25, -.1) node[below] {$n$};
    
    \node at (4.5, 2){$\simeq$};
    
    \draw[line width=2pt, red] (5,0)--(5,4);
    \draw[line width=2pt, red] (9,0)--(9,4);
    \draw[line width=2pt] (5,0)-- (9,0);
    \draw[line width=2pt] (5,4)--(9,4);    
    \draw (5.5,0)--(5.5,4);
    \draw (7.25, 0)--(7.25,4);
    \draw[dotted] (8, 0)--(8,4);
  \draw[dotted] (8.5, 0)--(8.5,4);

    \draw plot [smooth] coordinates {(6, 0) (6,1) (6.25, 1.5) (6.5, 2) (6.5,4)};
    \fill[white] (6.15, 1.2) rectangle (6.35, 1.8);
    \draw plot [smooth] coordinates {(6.5,0) (6.5, 1) (6.25, 1.5) (6,2) (6,4)};
    \filldraw[black] (6.5,0.75) circle (3pt);

    \draw (5.5, 0) node[below] {$1$};
    \draw (6.0, 0) node[below] {$k$};
    \draw (7.25, -.1) node[below] {$n$};
\end{tikzpicture}
\figcaption{Relation \eqref{c-sigma relations}} \label{fig: relation-2}
\end{figure}

Denote $\bar \tau=\sb_1\cdots\sb_{n-1}^2\cdots\sb_1$ and $\tau=\sigma_1\cdots\sigma_{n-1}^2\cdots\sigma_1$. For $\bar{\tt{r}}$  the relation \eqref{commutator relation}, we need to examine the 
 loop $[\yb_1,\xb_1]$.  Only the first point moves, the lift of its trajectory to $\R^2$ starting at $(u_1,u_1)$ is the boundary of the square $Q=[u_1,u_1+1]^2$, traversed clockwise. The interior of $Q$ contains exactly one preimage of $\overline D$ and one preimage of each base point $[u_k,u_k]$, $k\geq2$. Shrinking the trajectory inside $Q$, as in Figure \ref{fig: commutator}, shows that in $\pi_1(\U_n(\torus-D))$
$$
[\yb_1,\xb_1]=\bar \tau\,\bar\gamma .
$$

 \begin{figure}[ht]
 \centering
\begin{tikzpicture}[every node/.style={scale=.7}, scale=0.5]
\centering

\begin{scope}[shift={(-21,0)}]
   \draw  plot [smooth] coordinates {(10.5, .5) (13.5,.75) (13.5, 3.5) (10.5, 3.5) (10.5, .5)};

    \draw[stealth-] (13.55, 3.45)--(13.45, 3.54);
    \filldraw (10.5,.5) circle (0.8pt);
    \filldraw (10.8,0.8) circle (0.8pt);
    \filldraw (11.1,1.1) circle (0.8pt);
     \node at (11.6, 1.6){$\cdot$};
     \node at (11.7, 1.7){$\cdot$};
     \node at (11.8, 1.8){$\cdot$};
    \filldraw (12.4,2.4) circle (0.8pt);
        \draw[dotted] (13, 3) circle (0.25);

        \node at (14.5, 2) {$\simeq$};

    \draw plot [smooth] coordinates {(15.5, .5) (17.65, .75) (17.65, 2.65) (15.5, 2.65) (15.5, .5)};
    \draw[stealth-] (17.7, 2.6)--(17.6, 2.6875);

    \filldraw (17.65,.75) circle (3pt);
    \node at (18, .75) {$\underline{\scriptscriptstyle{r}}$};

    \filldraw (17.4, 2.4) circle (0.8pt);
     \node at (16.8, 1.8){$\cdot$};
     \node at (16.7, 1.7){$\cdot$};
     \node at (16.6, 1.6){$\cdot$};
    \filldraw (16.1, 1.1) circle (0.8pt);
    \filldraw (15.8, 0.8) circle (0.8pt);
    \filldraw (15.5, .5) circle (0.8pt);
        \draw[dotted] (18, 3) circle (0.25);

    \draw[line width=2pt, blue] (10,0)--(14,0);
    \draw[line width=2pt, blue] (10,4)--(14,4);
    \draw[line width=2pt, red] (10,0)--(10,4);
    \draw[line width=2pt, red] (14,0)--(14,4);

    \draw[line width=2pt, blue] (15,0)--(19,0);
    \draw[line width=2pt, blue] (15,4)--(19,4);
    \draw[line width=2pt, red] (15,0)--(15,4);
   \draw[line width=2pt, red] (19,0)--(19,4);
   
\end{scope}

    \draw[line width=2pt, red](0,0)--(0,4);
    \draw[line width=2pt, red](4,0)--(4,4);
    \draw[line width=2pt] (0,0)--(4,0);
    \draw[line width=2pt] (0,4)--(4,4);
  
      \draw(1,2)--(1,4);
    \draw (1.5,2)--(1.5,4);
    \draw(2.5,2)--(2.5,4);
    \draw[dotted](3.2,2)--(3.2,4);
    \draw[dotted](3.5,2)--(3.5,4);
    
       \fill[white] (0.95, 2.9) rectangle (1.05, 3.1);
    \fill[white] (1.45, 2.7) rectangle (1.55, 2.9);
    \fill[white] (2.45, 2.5) rectangle (2.55, 2.7);
    \fill[white] (3.15, 2.4) rectangle (3.25, 2.6);
    \fill[white] (3.45, 2.2) rectangle (3.55, 2.4);
  
     \draw plot [smooth] coordinates {(0.5,0) (0.8,0.8) (1, 1) (1.5, 1.2) (2, 1.3) (2.5, 1.4) (3.2, 1.5) (3.5,1.7) (3.75,2) (3.5, 2.3) (3.2, 2.5) (2.5, 2.6) (2, 2.7) (1.5, 2.8) (1, 3) (0.8,3.2) (0.5,4)};

      \fill[white] (0.9, 0.9) rectangle (1.1, 1.1);
    \fill[white] (1.4, 1.1) rectangle (1.6, 1.3);
    \fill[white] (2.4, 1.3) rectangle (2.6, 1.5);
    \fill[white] (3.1, 1.4) rectangle (3.3, 1.6);
    \fill[white] (3.4, 1.6) rectangle (3.6, 1.8);

    \draw(1,0)--(1,2);
    \draw (1.5,0)--(1.5,2);
     \node at (2,2){$\cdots$};
    \draw(2.5,0)--(2.5,2);
    \draw[dotted](3.2,0)--(3.2,2);
    \draw[dotted](3.5,0)--(3.5,2);

    \node at (4.5, 2){$\simeq$};
    
    \draw[line width=2pt, red](5,0)--(5,4);
    \draw[line width=2pt, red](9,0)--(9,4);
    \draw[line width=2pt] (5,0)--(9,0);
    \draw[line width=2pt] (5,4)--(9,4);
    
       \draw(6,2)--(6,4);
    \draw (6.5,2)--(6.5,4);
    \draw(7.5,2)--(7.5,4);
    \draw[dotted](8.2,2)--(8.2,4);
    \draw[dotted](8.5,2)--(8.5,4);
    \filldraw[black] (5.7,0.6) circle (3pt);
    \draw (5.7,0.6) node[anchor=east] {$\underline{\scriptscriptstyle{r}}$}; 
    
        \fill[white] (5.95, 2.9) rectangle (6.05, 3.1);
    \fill[white] (6.45, 2.7) rectangle (6.55, 2.9);
    \fill[white] (7.45, 2.5) rectangle (7.55, 2.7);
    
      \draw plot [smooth] coordinates {(5.5,0) (5.7,0.6) (5.8,0.8) (6, 1) (6.5, 1.2) (7, 1.3) (7.5, 1.4) (7.6, 1.5) (7.75,1.7) (7.9,2) (7.75, 2.3) (7.6, 2.5) (7.5, 2.6) (7, 2.7) (6.5, 2.8) (6, 3) (5.8,3.2) (5.5,4)};

    \fill[white] (5.9, 0.9) rectangle (6.1, 1.1);
    \fill[white] (6.4, 1.1) rectangle (6.6, 1.3);
    \fill[white] (7.4, 1.3) rectangle (7.6, 1.5);

    \draw(6,0)--(6,2);
    \draw (6.5,0)--(6.5,2);
     \node at (7,2){$\cdots$};
    \draw(7.5,0)--(7.5,2);
    \draw[dotted](8.2,0)--(8.2,2);
    \draw[dotted](8.5,0)--(8.5,2);
    

   \end{tikzpicture}
   \figcaption{Relation \eqref{heis commutator}: $[y_{1},x_1 ]=c_1^{r}\sigma_1 \cdots \sigma_{n-2} \sigma_{n-1}^{2} \sigma_{n-2} \cdots \sigma_1$}\label{fig: commutator}
\end{figure}
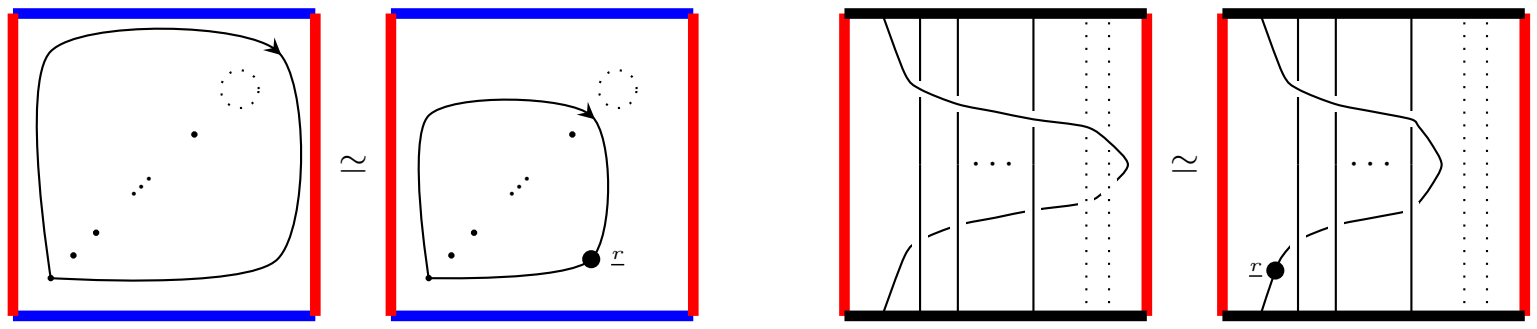

Here $\bar\gamma$ is represented by the following loop, in which the other points remain fixed. The first point moves along a path $\alpha$ from $[u_1,u_1]$ to a point $p_0\in\partial D$, avoiding the other base points. It then travels once clockwise around $\partial D$ and returns along $\alpha$. The class $\bar\gamma$ is trivial in $\pi_1(\U_n(\torus))$, which recovers \eqref{commutator relation}.
The first loop bounds the disk $\Psi(\overline D\times\{-\omega_r(p_0)\})$. The first point can be contracted along this disk while the other points, which lie over $\torus-\overline D$, stay fixed. For the second loop, apply the path version of \eqref{eq: slide} to $\eta^{(n)}\circ\alpha$; conjugated back to the base point along $\eta^{(n)}\circ\alpha$, this loop represents $c_1^r$. Therefore $\eta^{(n)}_*(\bar\gamma)=c_1^r$.

Applying $\eta^{(n)}_*$ to $[\yb_1,\xb_1]=\bar \tau\bar\gamma$ gives $[y_1,x_1]=\tau c_1^r$ which is \eqref{heis commutator}.  Therefore, in this case, $w_{\tt{r}}=c_1^r$ and the corresponding relation in $\pi_1(\U_n(\heis_r))$ is precisely \eqref{heis commutator}. By Theorem \ref{thm: presentation}, this completes the presentation of  $\pi_1(\U_n(\heis_r))$.
\end{proof}

\begin{remark}
In the $k$-th entry, $x_k(t)$ is the coset of $\<u_k,u_k;0\>\cdot\<t,0;0\>=\<u_k+t,u_k;0\>$. Also, $y_k$ is homotopic, relative to the base point, to the loop whose $k$-th entry is the coset of $\<u_k,u_k;0\>\cdot\<0,t;0\>=\<u_k,u_k+t;ru_kt\>$. Indeed, both loops lie over $\torus-D$ and project to $\yb_k$. Moreover, the difference of their $\Phi_r$-heights lifts to a continuous real-valued function of $t$ that vanishes at $t=0$ and $t=1$.

For $n=1$, let $p=\<\frac12,\frac12;0\>$. Lifting a loop at the base point to a path in $\heisr$ starting at $p$, and recording the element $g\in\heisrz$ such that the path ends at $pg$, sends $x_1$, $y_1$, $c_1$ to $a$, $b$, $k$ and reverses the order of products. Under this correspondence, \eqref{heis commutator} becomes $[a,b]=k^r$. This recovers $\pi_1(\heis_r)\cong\heisrz$ from \S\ref{sec: heis}, including the sign of the exponent.
\end{remark}

\subsection{} \label{sec: heis-g}
There is a strong relationship between the presentations in Theorem \ref{thm: pi1-heis} and Definition \ref{def:  GL-daag}, which leads to the interpretation of $\A_r^n$ as the fundamental group of a certain configuration space.

By construction, $\pi: \heis_r\to \torus$ is a principal $S^1$-bundle; the $S^1$ action on $\heis_r$ is given by $$\gamma\cdot [x,y;z]=[x,y;z+\gamma].$$
We denote $\heis_r^{n,g}=\heis_r \times_{S^1}\heis_r\times_{S^1}\cdots\times_{S^1}\heis_r$ the balanced product, that is, the space of orbits for the $(S^1)^{n-1}$ action on $\heis_r^n$ given by
$$(\gamma_1,\dots,\gamma_{n-1})\cdot ([x_1,y_1 ;z_1],\dots, [x_n,y_n ;z_n])= ([x_1,y_1 ;z_1+\gamma_1], [x_2,y_2 ;z_2-\gamma_1+\gamma_2],\dots, [x_n,y_n ;z_n-\gamma_{n-1}]).$$
The equivalence relation on $\heis_r^n$ whose equivalence classes are precisely the orbits of the $(S^1)^{n-1}$ action on $\heis_r^n$ is called gauge equivalence. We remark that $\Delta_{\heis_r^n}$ is stable under gauge equivalence; the \emph{singular locus} of $\heis_r^{n,g}$, denoted by $\Delta_{\heis_r^{n, g}}$, is the space of $(S^1)^{n-1}$ orbits on $\Delta_{\heis_r^n}$. The points in the complement of $\Delta_{\heis_r^{n,g}}$ are called regular points.

\begin{definition}
    The configuration space of $n$ \emph{ordered  points} on $\heis_r$ \emph{modulo gauge equivalence} is defined as
    $$\OO_n^g(\heis_r)=\heis_r^{n,g} - \Delta_{\heis_r^{n,g}}.$$
\end{definition}
The canonical map $\pi^g_{S^1}: \OO_n^g(\heis_r)\to \OO_n({\torus})$ is a $S^1$-principal bundle. 
\subsection{} 

The permutation action of $\mathfrak{S}_n$ on $\OO_n^g(\heis_r)$ is free and properly discontinuous. Therefore, the corresponding space of regular orbits is  a manifold.
\begin{definition}
    The configuration space of $n$ points on $\heis_r$ modulo gauge equivalence is defined as
    $$\U_n^g(\heis_r)={\mathfrak{S}_n}\backslash (\heis_r^{n,g} - \Delta_{\heis_r^{n,g}}).$$
\end{definition}
The canonical map $\pi^g_{\mathfrak{S}_n}: \OO_n^g(\heis_r)\to \U_n^g({\heis_r})$, is a $\mathfrak{S}_n$-principal bundle. 

\subsection{} The composition  $\OO_n^g(\heis_r)\xrightarrow[]{\pi_{S^1}} \OO_n(\torus) \xrightarrow[]{p_{\mathfrak{S}_n}} \U_n(\torus) $ is a $\mathfrak{S}_n\times S^1$-principal bundle. Therefore, using the notation of \S\ref{sec: pb}, we have the following commutative diagram
\begin{equation}\label{eq: comm-3}
\begin{tikzcd}
\OO_n^g(\heis_r) \arrow[r, "\pi^g_{\mathfrak{S}_n}"] \arrow[d,"\pi_{S^1}"] & \U_n^g(\heis_r) \arrow[d, "p_{S^1}"]\\
\OO_n(\torus) \arrow[r, "p_{\mathfrak{S}_n}"] & \U_n(\torus)
\end{tikzcd}
\end{equation}
Because the structure group is a direct product, the map $p_{S^1}: \U_n^g(\heis_r)\to \U_n(\torus)$ is a principal $S^1$-bundle. As a consequence, we obtain the following.
\begin{corollary}\label{cor: fibration-gauge}
 The map $p_{S^1}: \U_n^g(\heis_r)\to \U_n(\torus)$ is a principal $S^1$-bundle. In particular,
 there is a long exact sequence of homotopy groups
 $$\cdots \to \pi_{k+1}(\U_n(\torus)) \to \pi_k(S^1) \to \pi_k(\U_n^g(\heis_r)) \to \pi_k(\U_n(\torus)) \to \cdots \to \pi_1(\U_n(\torus)) \to 1.$$
\end{corollary}
The base points are those specified in \S\ref{sec: les-heis}.  By Corollary \ref{cor: Kpi1}(i) we obtain the following.
\begin{corollary}\label{cor: Kpi1-gauge}
    The regular orbit space under gauge equivalence $\U_n^g(\heis_r)$ is $K(\pi, 1)$.
\end{corollary}

\begin{theorem}\label{cor: cd}
For $n,r\geq 1$ we have
$$
\cd\pi_1(\U_n(\torus))=n+1,\qquad \cd\pi_1(\U_n(\heis_r))=2n+1,\qquad \cd\pi_1(\U_n^g(\heis_r))=n+2.
$$
\end{theorem}
\begin{proof}
We use the following properties of the cohomological dimension of a group $G$ \cite{Brown}*{Ch.~VIII, Proposition~2.4}. If $H$ is a subgroup of $G$, then $\cd H\leq \cd G$, with equality if $\cd G<\infty$ and $H$ has finite index in $G$; if $1\to N\to G\to G/N\to 1$ is exact, then $\cd G\leq \cd N+\cd G/N$. Moreover, if $M$ is a closed aspherical manifold of dimension $m$, then $H^m(\pi_1(M);\F_2)\cong H^m(M;\F_2)\neq 0$, and therefore $\cd \pi_1(M)\geq m$.

All the configuration spaces below are aspherical manifolds of finite dimension, so their fundamental groups have finite cohomological dimension. Moreover, the fundamental groups of $\OO_n(\torus)$, $\OO_n(\heis_r)$, and $\OO^g_n(\heis_r)$ are subgroups of index $n!$ in those of $\U_n(\torus)$, $\U_n(\heis_r)$, and $\U^g_n(\heis_r)$, respectively. Hence we may compute the cohomological dimensions using the ordered configuration spaces.

The map $(a_1,\dots,a_n)\mapsto \left(a_1,(a_2-a_1,\dots,a_n-a_1)\right)$ is a homeomorphism $\OO_n(\torus)\to \torus\times\OO_{n-1}(\torus-\{0\})$, where $\OO_0(\torus-\{0\})$ is a point. For $m\geq 1$, the map $\OO_m(\torus-\{0\})\to\OO_{m-1}(\torus-\{0\})$ that forgets the last point is a locally trivial fibration whose fiber is the torus with $m$ points removed \cite{FN}. The fiber has free fundamental group and the base is aspherical, so $\pi_1(\OO_m(\torus-\{0\}))$ is an extension of $\pi_1(\OO_{m-1}(\torus-\{0\}))$ by a free group. By induction on $m$, $\cd \pi_1(\OO_{n-1}(\torus-\{0\}))\leq n-1$, and therefore $$\cd\pi_1(\U_n(\torus))=\cd\pi_1(\OO_n(\torus))\leq n+1.$$ Since $\U_n(\torus)$ is aspherical, the homotopy long exact sequences of Corollaries \ref{cor: fibration} and \ref{cor: fibration-gauge} reduce to extensions of $\pi_1(\U_n(\torus))$ by $\Z^n$ and by $\Z$, respectively. Hence $\cd \pi_1(\U_n(\heis_r))\leq 2n+1$ and $\cd \pi_1(\U_n^g(\heis_r))\leq n+2$.

For the reverse inequalities, let $u_1,\dots,u_n$ be as in \S\ref{sec: les-heis} and consider the map
$$
\iota:(S^1)^{n+1}\to\OO_n(\torus),\qquad \iota(t_1,\dots,t_n,s)=\left([u_1+t_1,u_1+s],\dots,[u_n+t_n,u_n+s]\right).
$$
Let $\mathbf{x}^{(k)},\mathbf{y}^{(k)}\in H_1(\torus^n;\Z)$ be the classes of the horizontal and vertical circles in the $k$-th factor. The composition of $\iota$ with the inclusion $\OO_n(\torus)\subset\torus^n$ maps the standard generators of $\pi_1((S^1)^{n+1})=\Z^{n+1}$ to $\mathbf{x}^{(1)},\dots,\mathbf{x}^{(n)}$ and $\mathbf{y}^{(1)}+\cdots+\mathbf{y}^{(n)}$, which are linearly independent. Therefore, the morphism $\iota_*$ induced on fundamental groups is injective, and $\cd\pi_1(\OO_n(\torus))\geq n+1$.

Let $P\to (S^1)^{n+1}$ be the pullback along $\iota$ of the principal $(S^1)^n$-bundle $\OO_n(\heis_r)\to\OO_n(\torus)$ and let  $P^g\to (S^1)^{n+1}$ be the pullback along $\iota$ of the principal $S^1$-bundle $ \OO^g_n(\heis_r)\to\OO_n(\torus)$. Then, $P$ and $P^g$ are closed manifolds of dimensions $2n+1$ and $n+2$, which are aspherical by Corollary \ref{cor: Kpi1}(i). Since the bases of these four bundles are aspherical, their homotopy long exact sequences reduce to short exact sequences of fundamental groups. The canonical maps $P\to\OO_n(\heis_r)$ and $P^g\to\OO^g_n(\heis_r)$ induce the identity on the fundamental group of the fiber over the base point and the injective morphism $\iota_*$ on the quotients, so they are injective on fundamental groups. Therefore, $\cd\pi_1(\OO_n(\heis_r))\geq \cd\pi_1(P)\geq 2n+1$ and $\cd\pi_1(\OO^g_n(\heis_r))\geq\cd\pi_1(P^g)\geq n+2$.
\end{proof}

\subsection{} 
A presentation of the fundamental group of $\U_n^g(\heis_r)$ is described as follows.
\begin{theorem}\label{thm: pi1-gauge}
The fundamental group $\pi_1(\U_n^g(\heis_r))$ is the group generated by the elements $\st_k$, $1\leq k \leq {n-1}$,  $\xt_k, \yt_k$,  $1\leq k \leq {n}$, and $\ct$, that satisfy the relations \eqref{punctured} and

\begin{subequations}\label{eq: gauge relations}
      \begin{equation}\label{heis commutator-gauge}
            \yt_1 \xt_1= \ct^{r} \st_1\st_2\cdots \st_{n-1}^2\cdots \st_2 \st_1 \xt_1 \yt_1,
        \end{equation}
     \begin{equation}\label{central-gauge}
   \ct \text{ is central}.
    \end{equation}
\end{subequations}
\end{theorem}
\begin{proof}
The canonical map $\U_n(\heis_r)\to \U_n^g(\heis_r)$ is a $(S^1)^{n-1}$-principal bundle.  The long exact sequence of homotopy groups collapses to 
$$1 \to \pi_1((S^1)^{n-1}) \to \pi_1(\U_n(\heis_r)) \to \pi_1(\U_n^g(\heis_r)) \to 1.$$
We use Theorem \ref{thm: pi1-heis} to derive a presentation of $\pi_1(\U_n^g(\heis_r))$. We define the generators in the statement to be the images of the corresponding generators of $\pi_1(\U_n(\heis_r))$ under the above morphism, with $\ct_k$ being the image of $c_k$. The kernel is generated by elements $c_kc_{k+1}^{-1}$ for $1\leq k \leq n-1.$ This means that the additional relations among the generators of $\pi_1(\U_n^g(\heis_r))$ are $\ct_k=\ct_{k+1}$ for all $1 \leq k \leq n-1$. We denote $\ct=\ct_1$. With this notation, the relations \eqref{c-comm relations-2} and \eqref{c-sigma relations} become \eqref{central-gauge}.
\end{proof}
Combining Theorem \ref{thm: pi1-gauge} with Definition \ref{def: GL-daag} we obtain the following.
\begin{theorem}\label{cor: pi1-gauge}
The map sending the generators $\st_k$ to $T_k$, $1\leq k\leq n-1$, $\xt_k$, $\yt_k$ to $X_k$, $Y_k$, $1\leq k\leq n$, and $\ct$ to $q$ extends to a group isomorphism
    $\pi_1(\U_n^g(\heis_r))\to \A_r^n$.
\end{theorem}

\begin{corollary}\label{cor: center}
For $n,r\geq 1$, the center of $\A^n_r$ is the infinite cyclic group generated by $q$.
\end{corollary}
\begin{proof}
For $m\geq 0$, let $P_m=\pi_1(\OO_m(\torus-\{0\}))$, with $P_0$  trivial. Forgetting the last point gives an extension $1\to F_m\to P_m\to P_{m-1}\to 1$, where $F_m$, the fundamental group of the torus with $m$ points removed, is free of rank $m+1$ \cite{FN}. A central element of $P_m$ maps to a central element of $P_{m-1}$, which is trivial by induction on $m$. Hence it lies in $F_m$ and is central there, so it is trivial, since $F_m$ is a non-abelian free group. Therefore, $P_m$ has trivial center.

The translation action of $\torus$ on $\U_n(\torus)$ induces a morphism $\pi_1(\torus)\to\pi_1(\U_n(\torus))$ whose image $Z$ is central, since $\torus$ is connected. Under the homeomorphism $\OO_n(\torus)\to\torus\times\OO_{n-1}(\torus-\{0\})$ in the proof of Theorem \ref{cor: cd}, $Z$ corresponds to $\pi_1(\torus)$, so the center of $\pi_1(\OO_n(\torus))\cong\pi_1(\torus)\times P_{n-1}$ is $Z$. The $k$-th point of the loops $\xb_1\cdots\xb_n$ and $\yb_1\cdots\yb_n$ moves along the horizontal circle at height $u_k$, respectively along the vertical circle through $[u_k,u_k]$, and these circles are pairwise disjoint. Therefore, these loops are homotopic to the translations along the horizontal and vertical circles, and $Z$ is generated by the images of $X_{[1,n]}=X_1\cdots X_n$ and $Y_{[1,n]}=Y_1\cdots Y_n$. In particular, $X_{[1,n]}$ and $Y_{[1,n]}$ are central modulo $\<q\>$.

Let $w\in\A^n_r$ be central, and let $z$ be its image in $\pi_1(\U_n(\torus))$; by Corollary \ref{cor: fibration-gauge} and Theorem \ref{cor: pi1-gauge}, the kernel of $\A^n_r\to\pi_1(\U_n(\torus))$ is $\<q\>$. Then $z^{n!}$ lies in $\pi_1(\OO_n(\torus))$ and is central, so $z^{n!}\in Z$, and $$w^{n!}=X_{[1,n]}^aY_{[1,n]}^bq^m$$ for some $a,b,m\in\Z$. 

For $u\in\A^n_r$ central modulo $\<q\>$, the map $\A^n_r\to\<q\>$, $g\mapsto[g,u]=gug^{-1}u^{-1}$ is a morphism, and $[g,uv]=[g,u][g,v]$ if $u$ and $v$ are both central modulo $\<q\>$. By \eqref{daag X relations}, $T_i$ commutes with $X_{[1,n]}$. By \eqref{daag-r bracket}, $[Y_1,X_{[1,n]}]=q^r$ and $[Y_{[1,n]},X_{[1,n]}]=q^{rn}$. Therefore,
$$
[Y_1,w^{n!}]=q^{ra}\quad\text{and}\quad[X_{[1,n]},w^{n!}]=q^{-rnb}.
$$
Since $w^{n!}$ is central, $a=b=0$. Therefore, $z^{n!}=1$, so $z=1$, since $\pi_1(\U_n(\torus))$ is torsion free. So, $w\in\<q\>$.
\end{proof}




\section{The HOMFLY braid skein algebras associated to the Heisenberg manifold}\label{sec: heis-MS}

\subsection{}
Recall that the algebra $\H^n_{r, q,t}$ is the quotient of $\C[t^{\pm1}][\A^{n}_r]$  by the quadratic relations \eqref{quadratic}. By Theorem \ref{cor: pi1-gauge}  the quotient corresponds to the quotient of $\C[t^{\pm1}][\pi_1(\U_n^g(\heis_r))]$  by the HOMFLY skein relations in Figure \ref{homfly skein}. We denote this quotient by $\BSk^g_n(\heis_r)$.

\begin{corollary}\label{cor: skein-daha-g}
   The map sending the generators $\sb_k$ to $T_k$, $1\leq k\leq n-1$, $\xb_k$, $\yb_k$ to $X_k$, $Y_k$, $1\leq k\leq n$, and $c$, $s$ to $q$, $t$ extends to an algebra isomorphism $\BSk^g_n(\heis_r)\to \H^n_{r,q,t}$.  
\end{corollary}


\subsection{}

In a similar way, we can define $\BSk_n(\heis_r)$, the braid skein algebra of $\heis_r$ without the gauge equivalence.

\begin{corollary}\label{cor: skein-daha}
    The  algebras  $\BSk_n(\heis_r)$, $\BSk^g_n(\heis_r)$ and $\H^n_{r, q,t}$ are isomorphic.
\end{corollary}
\begin{proof}
Let us examine the corresponding quotient of $\C[t^{\pm1}][\pi_1(\U_n(\heis_r))]$ and note that $\sigma_k-\sigma_k^{-1}=s-s^{-1}$ is a non-zero scalar.
Then, $c_k \sigma_k = \sigma_k c_{k+1}$ and $\sigma_k c_k=c_{k+1} \sigma_k$ imply that
$$c_k(\sigma_k - \sigma_k^{-1})=(\sigma_k - \sigma_k^{-1})c_{k+1,}$$
which forces $c_k=c_{k+1}$.
Therefore, this quotient is isomorphic to $\BSk^g_n(\heis_r)$.
\end{proof}

\subsection{}\label{sec: ms-heis}
There is also a clear relationship between $\BSk_n(\heis_1)$ and $\BSk^{\MS}_n(\torus^*)$. In the case of  $\BSk^{\MS}_n(\torus^*)$, the scalar $c$ or $c^{-1}$ was obtained by pulling strands through the puncture. It was clear that $c$ even as a scalar, had some topological significance. The significance of the puncture in $\torus$ remained mysterious. 

The skein algebra $\BSk_n(\heis_1)$ is isomorphic to $\mathbb{H}^n_{q,t}$ and it does not involve any relation aside from the usual skein relations. The role of the puncture is played by the disk where there is a transition between two local trivializations of the $S^1$-bundle over $\torus$. Furthermore, $c$ has clear topological meaning as the homotopy class of a loop around the circular fiber. For the following statement, recall the definition of the disk $D$ and the vertical fiber $S^1$ in the graphical calculus for loops in $\heis_r$ described in \S\ref{sec: heis-graphical}.

\begin{theorem}
Let  $\psi: \BSk^{\MS}_n(\torus^*)\to \BSk_n(\heis_1)$  be the $\C[t^{\pm1}]$-algebra map  that identifies braids in $\torus^*$ to braids in $(\torus- D)\times S^1$  with trivial $S^1$-component and sends $c$ to the degree one path around the vertical fiber $S^1$. Then, $\psi$ is an isomorphism.
\end{theorem}

To conclude, $\BSk_n^{\MS}(\torus^*)$ can be regarded as an informal model of $\BSk_n(\heis_1)$. It considers only paths that stay in a local trivialization (the complement of $D$), but when homotopies do go through the trivialization above the small disk, a contribution of a formal parameter is recorded. The advantage is that this allows one to regard $\BSk_n(\heis_1)$ as a version of a skein algebra over a surface (the punctured torus), although it obscures the true topological origin of such a formalism. However, the fact that $\A$ is the fundamental group $\pi_1(\U_n^g(\heis_1))$ of a $K(\pi,1)$ manifold has immediate group theoretic consequences (Corollaries \ref{state-B} and \ref{state-C}) that are not accessible from the Morton-Samuelson construction.

\section{Mapping classes and automorphisms of \texorpdfstring{$\A^n_r$}{the double affine braid group}}\label{sec: B3}

\subsection{}
A central feature of double affine Artin groups and Hecke algebras is the action of the braid groups of type $A_2$, $B_2$, or $G_2$ (depending on the twist number associated to each double affine Artin group or Hecke algebra) as outer  automorphisms  \cites{Ch-book, IS}. In this section, using the connection with the configuration spaces $\U^g_n(\heis_r)$,  we show that these automorphisms arise from the mapping class group of the punctured torus. More precisely, mapping classes of the base torus that are trivial near the disk $D^+$ of Convention \ref{conv: D} lift to fiber preserving homeomorphisms of $\heis_r$, through the trivialization of $\heis_r$ over $\torus-D$. These homeomorphisms act on $\U^g_n(\heis_r)$ and fix the base point, and thus produce an action of the braid group on three strand  $B_3$ on $\A^n_r$ by automorphisms. The kernel of $B_3\to\SL_2(\Z)$ acts by conjugation by the full twist (Theorem \ref{thm: B3}).

Throughout this section, $D$, $D^+$, $\delta$, $\eta$, and $\Phi_r:(\torus-D)\times S^1\to\heis_r$ are as in Convention \ref{conv: D}, and $\eta^{(n)}$ is the map defined in the proof of Theorem \ref{thm: pi1-heis}. For $g$ an element of  a group, we denote by $\Ad(g)$ the inner automorphism $h\mapsto ghg^{-1}$.

\subsection{}
The complement $\torus-\overline{D^+}$ is the union of the strips $\{0<x<\delta\}$ and $\{0<y<\delta\}$. Let $\Homeo_{D^+}(\torus)$ be the group of orientation-preserving homeomorphisms of $\torus$ that restrict to the identity on a neighborhood of $\overline{D^+}$. Let $\Gamma$ be the group of isotopy classes of such homeomorphisms, where isotopies are required to stay in $\Homeo_{D^+}(\torus)$. Since $D^+-\overline D$ is an annulus, $\Gamma$ is also the mapping class group of $\torus-D$ relative to its boundary. Therefore, $\Gamma$ is the mapping class group of the torus with one boundary component, and  is isomorphic to $B_3$ (the braid group on three strands) \cite{FM}*{\S 3.6.4}.

Consider the simple closed curves $a=\{y=\delta/2\}$ and $b=\{x=\delta/2\}$, together with their annular neighborhoods $A_a=\{\delta/4<y<3\delta/4\}$ and $A_b=\{\delta/4<x<3\delta/4\}$, which are contained in $\torus-\overline{D^+}$. Let $t_a$, $t_b\in\Gamma$ be the Dehn twists supported in $A_a$ and $A_b$, oriented so that their action on $H_1(\torus;\Z)=\Z\mathbf{x}\oplus\Z\mathbf{y}$ is
\begin{equation}\label{eq: twist-homology}
t_a:\ \mathbf{x}\mapsto\mathbf{x},\ \mathbf{y}\mapsto\mathbf{y}+\mathbf{x},\qquad t_b:\ \mathbf{x}\mapsto \mathbf{x}-\mathbf{y},\ \mathbf{y}\mapsto\mathbf{y}.
\end{equation}
Here $\mathbf{x}$ and $\mathbf{y}$ are the classes of the horizontal and vertical loops. We recall the following facts from \cite{FM}*{\S3.6.4}:
\begin{enumerate}
\item $\Gamma=\langle t_a,t_b~|~t_at_bt_a=t_bt_at_b\rangle$;
\item the generator $(t_at_b)^6$ of the center of $\Gamma$ is the Dehn twist $t_\partial$ along a curve parallel to $\partial D^+$;
\item the action on $H_1(\torus;\Z)$ induces a surjection $\Gamma\to\SL_2(\Z)$ whose kernel is generated by $t_\partial$.
\end{enumerate}

\subsection{}
Recall that $\Phi_r:(\torus-D)\times S^1\to\heis_r$ is a homeomorphism onto $\pi^{-1}(\torus-D)$ and is $S^1$-equivariant,
$$\Phi_r(p,z+\gamma)=\gamma\cdot\Phi_r(p,z),\qquad p\in\torus-D,\ z,\gamma\in S^1.$$
We denote by $\Homeo_{D^+}(\heis_r)$ the group of orientation-preserving homeomorphisms of $\heis_r$ that restrict to the identity on a neighborhood of $\pi^{-1}(\overline{D^+})$.
\begin{lemma}\label{lem: lift}
For $f\in\Homeo_{D^+}(\torus)$ define $\tilde f:\heis_r\to\heis_r$ by
$$\tilde f\left(\Phi_r(p,z)\right)=\Phi_r(f(p),z),\quad p\in\torus-D,\ z\in S^1,\qquad\text{and}\qquad \tilde f|_{\pi^{-1}(\overline D)}=\mathrm{id}.$$
Then $\tilde f\in\Homeo_{D^+}(\heis_r)$, $\tilde f$ covers $f$, and $\tilde f$ commutes with the $S^1$-action. Moreover, $\widetilde{fg}=\tilde f\tilde g$, and an isotopy in $\Homeo_{D^+}(\torus)$ between $f$ and $g$ lifts to an isotopy in $\Homeo_{D^+}(\heis_r)$ between $\tilde f$ and $\tilde g$.
\end{lemma}
\begin{proof}
Since $f$ is the identity on a neighborhood of $\overline{D^+}\supset\overline D$, the two prescriptions agree on a neighborhood of $\pi^{-1}(\partial D)$. They define a homeomorphism, which is the identity over the neighborhood of $\overline{D^+}$ on which $f$ is the identity. The remaining assertions follow from the $S^1$-equivariance of $\Phi_r$ and from the formula defining $\tilde f$, applied to each stage of an isotopy.
\end{proof}

\noindent For $f\in\Homeo_{D^+}(\torus)$, the diagonal action of $\tilde f$ on $\heis_r^n$ preserves $\Delta_{\heis^n_r}$, since $\tilde f$ covers the bijection $f$. It commutes with the action of $(S^1)^n$, hence with gauge equivalence, and with the permutation action of $\mathfrak S_n$. It therefore induces homeomorphisms of $\U_n(\heis_r)$ and of $\U_n^g(\heis_r)$, which we denote by $\tilde f^{(n)}$. Since $\tilde f\in\Homeo_{D^+}(\heis_r)$, these homeomorphisms fix every configuration that lies over $D^+$, in particular the base points. We identify $\pi_1(\U^g_n(\heis_r))$ and $\A^n_r$ as in Theorem \ref{cor: pi1-gauge}.

\begin{proposition}\label{prop: Gamma-action}
The map $[f]\mapsto \tilde f^{(n)}_*$ defines a group morphism
$$\rho:\Gamma\to \Aut\left(\pi_1(\U^g_n(\heis_r))\right)\simeq \Aut(\A^n_r).$$
 The same construction defines a morphism $\Gamma\to \Aut(\pi_1(\U_n(\heis_r)))$,  compatible with the canonical surjection $\pi_1(\U_n(\heis_r))\to\pi_1(\U^g_n(\heis_r))$.
\end{proposition}
\begin{proof}
By Lemma \ref{lem: lift}, $\tilde  f^{(n)}_*$ depends only on the isotopy class of $f$, since the lifted isotopies fix the base point, and $f\mapsto\tilde  f^{(n)}_*$ is multiplicative.
\end{proof}

\subsection{} We denote by $\Delta^2=(T_1T_2\cdots T_{n-1})^n$ the full twist.
\begin{theorem}\label{thm: B3}
The automorphisms $\rho(t_a)$ and $\rho(t_b)$ act as follows
\begin{equation}\label{eq: tau-pm}
\begin{aligned}
\rho(t_a):&\quad T_k\mapsto T_k,\quad X_k\mapsto X_k,\quad Y_k\mapsto Y_k\,T_{k-1}\cdots T_1X_1T_1^{-1}\cdots T_{k-1}^{-1},\quad q\mapsto q,\\
\rho(t_b):&\quad T_k\mapsto T_k,\quad Y_k\mapsto Y_k,\quad X_k\mapsto X_k\,T_{k-1}^{-1}\cdots T_1^{-1}Y_1^{-1}T_1\cdots T_{k-1},\quad q\mapsto q.
\end{aligned}
\end{equation}
The automorphism  $\rho\left(t_\partial\right)=\Ad(\Delta^2)$.
\end{theorem}
\begin{proof}
Remark that for any $f\in \Gamma$  the loops representing $T_k$ stay above $D^+$, where $\tilde f$ is the identity. The loop representing $q$ is a fiber over the base point, which is also fixed by $\tilde f$. This proves that $\rho(t_a)$ and $\rho(t_b)$ fix $T_k$, $1\leq k\leq n-1$, and $q$.  The loop representing $X_k$ lies over the horizontal circle at height $u_k>\delta$, which is disjoint from $A_a$. Similarly, the loop representing $Y_k$ lies over the vertical circle $x=u_k$, which is disjoint from $A_b$. This proves that $\rho(t_a)$ fixes $X_k$ and $\rho(t_b)$ fixes $Y_k$, $1\leq k\leq n$.

For the remaining claims, note first that $\eta(p)=\Phi_r(p,0)$ for $p\in\torus-D$. Hence, by Lemma \ref{lem: lift}, $\tilde f\circ \eta=\eta\circ f$ on $\torus-D$ for every $f\in\Homeo_{D^+}(\torus)$, and therefore
$$\tilde f^{(n)}\circ \eta^{(n)}=\eta^{(n)}\circ f^{(n)},$$
where $f^{(n)}$ is the homeomorphism of $\U_n(\torus-D)$ induced by $f$. Both $\eta^{(n)}$ and $f^{(n)}$ fix the base points, so $\rho(f)\circ \eta^{(n)}_*=\eta^{(n)}_*\circ f^{(n)}_*$, where $\eta^{(n)}_*$ is followed by the projection to $\pi_1(\U^g_n(\heis_r))$. By construction, $\eta^{(n)}_*$ maps $\xb_k$, $\yb_k$ to $x_k$, $y_k$, whose images in $\A^n_r$ are $X_k$, $Y_k$ (Theorem \ref{cor: pi1-gauge}). It is therefore enough to prove that
$$t_{a*}^{(n)}(\yb_1)=\yb_1\xb_1\qquad\text{and}\qquad t_{b*}^{(n)}(\xb_1)=\xb_1\yb_1^{-1}\qquad\text{in }\pi_1(\U_n(\torus-D)).$$
These identities involve no fiber coordinates.

We represent $t_a$ and $t_b$ by $t_a([x,y])=[x+h(y),y]$ and $t_b([x,y])=[x,y-h(x)]$. Here $h:\R\to[0,1]$ is continuous and nondecreasing, with $h=0$ on $(-\infty,\delta/4]$ and $h=1$ on $[3\delta/4,\infty)$. These representatives satisfy \eqref{eq: twist-homology}.

Only the first point moves along $\yb_1$, which is the vertical loop $t\mapsto[u_1,u_1+t]$. It meets $A_a$ in a single arc, near its end. The loop $t_a\circ\yb_1$ differs from $\yb_1$ only along this arc, where it also winds once around $A_a$ in the positive horizontal direction. Inside $A_a$, this arc is homotopic relative to its endpoints to the vertical arc with the loop $a$ inserted at $[u_1,\delta/2]$. Since the other points lie outside $A_a$, we get $t_{a*}^{(n)}(\yb_1)=\yb_1\,\bar\ell_a$. Here $\bar\ell_a$ follows $\yb_1$ backwards from $[u_1,u_1]$ to $[u_1,\delta/2]$, traverses $a$, and returns.

For $\delta/2\leq s\leq u_1$, replace $a$ by the horizontal circle at height $s$, and the vertical segment by the segment from $[u_1,s]$ to $[u_1,u_1]$. This gives a homotopy from $\bar\ell_a$ to $\xb_1$. During this homotopy only the first point moves, inside the strip $\{\delta/2\leq y\leq u_1\}$. This strip is disjoint from $\overline D$ and contains no other point of the base configuration, because $u_k>u_1$ for $k\geq2$. Hence $t_{a*}^{(n)}(\yb_1)=\yb_1\xb_1$. 

The second identity follows in the same way, with the roles of the coordinates exchanged.  Finally, the relations \eqref{daag X relations} and \eqref{daag Y relations} give $X_{k+1}=T_kX_kT_k$ and $Y_{k+1}=T_k^{-1}Y_kT_k^{-1}$. The formulas \eqref{eq: tau-pm} follow by induction on $k$.

The twist $t_\partial$ is supported in an annular neighborhood  $C\subset\torus-\overline{D^+}$ of $\partial D^+$. It is isotopic to the identity through homeomorphisms $\chi_\lambda$ of $\torus$ which rotate $\overline{D^+}$ by the angle $2\pi \lambda$ and are the identity outside $D^+\cup C$. These homeomorphisms lift to $\heis_r$ as follows: as the rotation times the identity in a trivialization of $\pi^{-1}(\overline{D^+})$, and as $\chi_\lambda\times\mathrm{id}$, corrected by a fiber rotation, in the trivialization $\Phi_r$ over $C$. At $\lambda=1$ the lift is a homeomorphism $F$ of $\heis_r$ covering the identity. It is the identity outside $\pi^{-1}(C)$ and rotates the fibers over $C$. The automorphism $F_*$ is trivial: a loop based over $D^+$ crosses $C$ inward and outward the same number of times, so the fiber contributions, which are central, cancel.

On the other hand, along the lifted isotopy the base point traces the loop in which the base configuration makes one full turn inside $D^+$, with constant fiber coordinate. Since the loops representing $T_k$ lie above $D^+$, this loop represents $\Delta^2$. Therefore $\rho(t_\partial)=\Ad(\Delta^2)$.
\end{proof}

\begin{remark}
The same construction applies to $\U_n(\heis_r)$. In the presentation of Theorem \ref{thm: pi1-heis}, the mapping classes fix $\sigma_k$ and $c_k$. The computation in the proof of Theorem \ref{thm: B3} gives $$\rho(t_a)(y_1)=y_1x_1\quad \text{and} \quad\rho(t_b)(x_1)=x_1y_1^{-1}.$$
\end{remark}


\begin{corollary}\label{cor: SL2-out}
The morphism $\rho$ induces a morphism $\SL_2(\Z)\to\Out(\A^n_r)$. Its composition with the map $\Out(\A^n_r)\to\Aut(\Z^2)$ induced by $X_k\mapsto\mathbf{x}$, $Y_k\mapsto\mathbf{y}$, $T_k\mapsto 0$, $q\mapsto 0$ is the standard action of $\SL_2(\Z)$ on $\Z^2$.
\end{corollary}
\begin{proof}
By Theorem \ref{thm: B3}, the kernel of $\Gamma\to\SL_2(\Z)$, which is generated by $t_\partial$, acts by inner automorphisms. The second statement follows from \eqref{eq: twist-homology}.
\end{proof}

\begin{corollary}\label{cor: B3-daha}
The morphism $\rho$  descends to an action of $\Gamma$ on $\H^n_{r,q,t}\cong\BSk^g_n(\heis_r)$.
\end{corollary}

\begin{remark}
For $r=1$, the homeomorphisms $\tilde f$ preserve the product structure of $(\torus-D)\times S^1\subset\heis_1$ used in \S\ref{sec: ms-heis}. We therefore expect the action of Corollary \ref{cor: B3-daha} to correspond, under the isomorphism of \S\ref{sec: ms-heis}, to the natural action of mapping classes of the punctured torus on $\BSk^{\MS}_n(\torus^*)$. 
\end{remark}

For $\alpha,\beta\in\frac1r \Z$, the assignment
\begin{equation}\label{eq: central-twist}
\gamma_{\alpha,\beta}:\quad T_k\mapsto T_k,\quad X_k\mapsto q^{\alpha}X_k,\quad Y_k\mapsto q^{\beta}Y_k,\quad q\mapsto q
\end{equation}
defines an  automorphism $\gamma_{\alpha,\beta}\in \Aut(\A^n_r)$ which we call  \emph{central twist} automorphism.

\begin{remark}
The automorphisms $\rho(t_a)$, $\rho(t_b)$  are versions of Cherednik's automorphisms  $\tau_\pm$ of the double affine braid group and of the DAHA of type $\GL_n$ \cites{Ch-book, SV}. In the usual normalizations, half-integral powers of $q$ appear in the formulas \eqref{eq: tau-pm} and therefore they are automorphisms of $\A^n_{2}$. These correspond to compositions of  $\rho(t_a)$, $\rho(t_b)$ with central twists $\gamma_{\alpha,\beta}$ with $\alpha,\beta\in\frac12\Z$. 
\end{remark}

\section{The word problem}\label{sec: word}

\subsection{} We expect that, despite not being associated to Coxeter groups \cite{IS}*{Appendix B}, the fundamental groups of the configuration spaces studied here, and especially the double affine Artin groups, satisfy the fundamental conjectures on Artin-Tits groups, as formulated for example in \cite{GP}*{Conjectures A-D} (with the obvious modification of the center conjecture). For example, as a consequence of the $K(\pi,1)$ property they are torsion free and have finite cohomological dimension. In this section we show that they have solvable word problem.

A finitely generated group has \emph{solvable word problem} if there is an algorithm that decides whether a word in a finite set of generators and their inverses represents the identity. This property does not depend on the finite generating set, and it passes to finitely generated subgroups. Below we use freely that the class of finitely presented groups is closed under extensions \cite{holt2005handbook}*{Theorem 2.55} and under passage to subgroups of finite index.

The braid group of the torus is known to have solvable word problem \cite{G-M}*{\S6}. We show that the fibrations of \S\ref{sec: heis-config} propagate this property to the fundamental groups of the configuration spaces of $\heis_r$, and in particular to the double affine braid groups $\A^n_r$.  For the braid groups and, more generally, for the Artin groups of finite type, the word problem is solved through the use of the relationship between the group and the positive monoid defined by the same generators and relations \cites{Gar, Del}. The property that plays the key role is the fact that the monoid embeds in the group. In our case, $\A^n_r$ and $\pi_1(\U_n(\heis_r))$ contain discrete Heisenberg groups and, as we explain below, admit no Garside structure.

We make use of the  following basic transfer properties.
\begin{lemma}\label{lem: wp-extension}
Let $G$ be a finitely presented group.
\begin{enumerate}[label=(\roman*)]
\item If $N$ is a finitely generated normal subgroup of $G$ such that $N$ and $G/N$ have solvable word problem, then $G$ has solvable word problem.
\item If a subgroup of finite index of $G$ has solvable word problem, then $G$ has solvable word problem.
\end{enumerate}
\end{lemma}
\begin{proof}
For part (i), fix a finite presentation of $G$ and words $n_1,\dots,n_k$ that represent the generators of $N$. Given a word $w$, if its image in $G/N$ is non-trivial, then $w\neq 1$. Otherwise, $w$ represents an element of $N$ and it is equal in $G$ to a word $v$ in $n_1^{\pm1},\dots,n_k^{\pm1}$. In a recursively enumerable nonempty set a specified element can be found in finite time.
Since $G$ is finitely presented, the set of pairs of words that are equal in $G$ is recursively enumerable, and a word $v$ in $n_1^{\pm1},\dots,n_k^{\pm1}$ that it is equal to $w$ in  $G$ can be found in finite time. Then $w=1$ if and only if $v=1$ in $N$, which is decidable. 

For (ii), let $H$ be a subgroup of finite index with solvable word problem, and let $K$ be the intersection of the conjugates of $H$. Then $K$ is the kernel of the action of $G$ on the left $H$ cosets, therefore it is a normal subgroup of finite index.  By Schreier's lemma, any finite-index subgroup of a finitely generated group is itself finitely generated, so $K$ is finitely generated. Furthermore, $K$ has solvable word problem as a finitely generated subgroup of $H$, and $G/K$ is finite. The claim follows from part (i).
\end{proof}

\subsection{} The main result of this section is the following.
\begin{theorem}\label{thm: G-word}
For $n,r\geq 1$, the groups  $\pi_1(\U_n(\heis_r))$ and $\pi_1(\U_n^g(\heis_r))$ have solvable word problem. In particular, the double affine braid groups $\A^n_r$ have solvable word problem.
\end{theorem}
\begin{proof}
The two groups in the statement and $\pi_1(\torus)$ are finitely presented by Proposition \ref{prop: torus}, Theorem \ref{thm: pi1-heis}, and Theorem \ref{thm: pi1-gauge}. For $m\geq 0$, let $P_m=\pi_1(\OO_m(\torus-\{0\}))$, with $P_0$ trivial. By the proof of Theorem \ref{cor: cd}, $P_m$ is an extension of $P_{m-1}$ by a free group of finite rank, $\pi_1(\OO_n(\torus))\cong\pi_1(\torus)\times P_{n-1}$, and $\pi_1(\OO_n(\torus))$ has index $n!$ in $\pi_1(\U_n(\torus))$. Since free groups and $\Z^2$ have solvable word problem, by using Lemma \ref{lem: wp-extension}(i) it follows by induction on $m$  that $P_{n-1}$ and $\pi_1(\OO_n(\torus))$ have solvable word problem. From Lemma \ref{lem: wp-extension}(ii) we obtain that $\pi_1(\U_n(\torus))$ has solvable word problem (see also  \cite{G-M}*{\S6}). Since $\U_n(\torus)$ is aspherical, the homotopy exact sequences of Corollary \ref{cor: fibration} and Corollary \ref{cor: fibration-gauge} reduce to extensions of $\pi_1(\U_n(\torus))$ by $\Z^n$ and by $\Z$, respectively, and Lemma \ref{lem: wp-extension}(i) proves the claim for $\pi_1(\U_n(\heis_r))$ and $\pi_1(\U_n^g(\heis_r))$. The last claim follows from Theorem \ref{cor: pi1-gauge}.
\end{proof}

\begin{proposition}\label{prop: heis-sub}
Let $n,r\geq 1$. Then, $\A^n_r$ and $\pi_1(\U_n(\heis_r))$  are not biautomatic, Garside, or CAT(0) groups.
\end{proposition}
\begin{proof}
Polycyclic subgroups of biautomatic groups are virtually abelian \cite{GS} and Garside groups are biautomatic \cite{DehGar}. Furthermore, by the Solvable Subgroup Theorem \cite{BH}*{Theorem II.7.8} in a CAT(0) group solvable (in particular, polycyclic) subgroups are virtually abelian. All our claims follow if we show that $\A^n_r$ and $\pi_1(\U_n(\heis_r))$ contain polycyclic subgroups that are not virtually abelian. 

Let $X_{[1,n]}=X_1\cdots X_n$ and $Y_{[1,n]}=Y_1\cdots Y_n$. 
The subgroup of $\A^n_r$ generated by $X_{[1,n]}$ and $Y_{[1,n]}$ is isomorphic to $\heisz=\heis_{1,\Z}$ which is polycyclic and it is not virtually abelian. By the proof of Theorem \ref{thm: pi1-gauge} and Theorem \ref{cor: pi1-gauge}, $\A^n_r$ is the quotient of $\pi_1(\U_n(\heis_r))$ by a normal subgroup isomorphic to $\Z^{n-1}$. The preimage of the subgroup generated by $X_{[1,n]}$ and $Y_{[1,n]}$ is therefore polycyclic, and it is not virtually abelian since it maps onto $\heis_{1,\Z}$. 
\end{proof}
In $\pi_1(\U_n(\torus))$, the images of $X_{[1,n]}$ and $Y_{[1,n]}$ commute, so Proposition \ref{prop: heis-sub} gives no information on the braid group of the torus.

\begin{AI}
Claude Opus 5.5 was used for proofreading the manuscript and to revise the exposition.
\end{AI}


\begin{bibdiv}
\begin{biblist}[\normalsize]
\BibSpec{article}{%
+{}{\PrintAuthors} {author}
+{,}{ }{title}
+{.}{ \textit}{journal}
+{}{ \textbf} {volume}
+{}{ \PrintDatePV}{date}
+{,}{ no. }{number}
+{,}{ }{pages}
+{,}{ }{status}
+{.}{}{transition}
}

\BibSpec{book}{%
+{}{\PrintAuthors} {author}
+{,}{ \textit}{title}
+{.}{ }{series}
+{,}{ vol. } {volume}
+{,}{ \PrintEdition} {edition}
+{,}{ }{publisher}
+{,}{ }{place}
+{,}{ }{date}
+{,}{ }{status}
+{.}{}{transition}
}

\BibSpec{collection.article}{
+{}{\PrintAuthors} {author}
+{,}{ \textit}{title}
+{.}{ In: \textit}{conference}
+{,}{ }{pages}
+{.}{ }{series}
+{,}{ vol. } {volume}
+{,}{ }{publisher}
+{,}{ }{place}
+{,}{ }{date}
+{,}{ }{status}
+{.}{}{transition}
}



\bib{All}{article}{
   author={Allcock, Daniel},
   title={Braid pictures for Artin groups},
   journal={Trans. Amer. Math. Soc.},
   volume={354},
   date={2002},
   number={9},
   pages={3455--3474},
   issn={0002-9947},
   review={\MR{1911508}},
   doi={10.1090/S0002-9947-02-02944-6},
}

\bib{Arth}{article}{
   author={Arthamonov, S.},
   title={Classical limit of genus two DAHA},
   journal={Selecta Math. (N.S.)},
   volume={31},
   date={2025},
   number={1},
   pages={Paper No. 19, 62},
   issn={1022-1824},
   review={\MR{4854172}},
   doi={10.1007/s00029-024-01009-2},
}


\bib{bellingeri}{article}{
   author={Bellingeri, Paolo},
   title={On presentations of surface braid groups},
   journal={J. Algebra},
   volume={274},
   date={2004},
   number={2},
   pages={543--563},
   issn={0021-8693},
   review={\MR{2043362}},
   doi={10.1016/j.jalgebra.2003.12.009},
}


\bib{Bess}{article}{
   author={Bessis, David},
   title={Finite complex reflection arrangements are $K(\pi,1)$},
   journal={Ann. of Math. (2)},
   volume={181},
   date={2015},
   number={3},
   pages={809--904},
   issn={0003-486X},
   review={\MR{3296817}},
   doi={10.4007/annals.2015.181.3.1},
}


\bib{birman}{article}{
   author={Birman, Joan S.},
   title={On braid groups},
   journal={Comm. Pure Appl. Math.},
   volume={22},
   date={1969},
   pages={41--72},
   issn={0010-3640},
   review={\MR{0234447}},
   doi={10.1002/cpa.3160220104},
}


\bib{BH}{book}{
   author={Bridson, Martin R.},
   author={Haefliger, Andr\'{e}},
   title={Metric spaces of non-positive curvature},
   series={Grundlehren der mathematischen Wissenschaften [Fundamental
   Principles of Mathematical Sciences]},
   volume={319},
   publisher={Springer-Verlag, Berlin},
   date={1999},
   pages={xxii+643},
   isbn={3-540-64324-9},
   review={\MR{1744486}},
   doi={10.1007/978-3-662-12494-9},
}


\bib{Brown}{book}{
   author={Brown, Kenneth S.},
   title={Cohomology of groups},
   series={Graduate Texts in Mathematics},
   volume={87},
   publisher={Springer-Verlag, New York-Berlin},
   date={1982},
   pages={x+306},
   isbn={0-387-90688-6},
   review={\MR{672956}},
}



\bib{Ch}{article}{
   author={Cherednik, Ivan},
   title={Double affine Hecke algebras and Macdonald's conjectures},
   journal={Ann. of Math. (2)},
   volume={141},
   date={1995},
   number={1},
   pages={191--216},
   issn={0003-486X},
   review={\MR{1314036}},
   doi={10.2307/2118632},
}

\bib{Ch-book}{book}{
   author={Cherednik, Ivan},
   title={Double affine Hecke algebras},
   series={London Mathematical Society Lecture Note Series},
   volume={319},
   publisher={Cambridge University Press, Cambridge},
   date={2005},
   pages={xii+434},
   isbn={0-521-60918-6},
   review={\MR{2133033}},
   doi={10.1017/CBO9780511546501},
}



\bib{configsp}{collection.article}{
   author={Cohen, Frederick R.},
   title={Introduction to configuration spaces and their applications},
   conference={Braids},
      series={Lect. Notes Ser. Inst. Math. Sci. Natl. Univ. Singap.},
      volume={19},
      publisher={World Sci. Publ., Hackensack, NJ},
   date={2010},
   pages={183--261},
   review={\MR{2605307}},
   doi={10.1142/9789814291415_0003},
}




\bib{DehGar}{article}{
   author={Dehornoy, Patrick},
   title={Groupes de Garside},
   language={French, with English and French summaries},
   journal={Ann. Sci. \'{E}cole Norm. Sup. (4)},
   volume={35},
   date={2002},
   number={2},
   pages={267--306},
   issn={0012-9593},
   review={\MR{1914933}},
   doi={10.1016/S0012-9593(02)01090-X},
}


\bib{DMM}{article}{
   author={Digne, Fran\c{c}ois},
   author={Marin, Ivan},
   author={Michel, Jean},
   title={The center of pure complex braid groups},
   journal={J. Algebra},
   volume={347},
   date={2011},
   pages={206--213},
   issn={0021-8693},
   review={\MR{2846406}},
   doi={10.1016/j.jalgebra.2011.06.034},
}


\bib{FN}{article}{
   author={Fadell, Edward},
   author={Neuwirth, Lee},
   title={Configuration spaces},
   journal={Math. Scand.},
   volume={10},
   date={1962},
   pages={111--118},
   issn={0025-5521},
   review={\MR{141126}},
   doi={10.7146/math.scand.a-10517},
}



\bib{Gar}{article}{
   author={Garside, F. A.},
   title={The braid group and other groups},
   journal={Quart. J. Math. Oxford Ser. (2)},
   volume={20},
   date={1969},
   pages={235--254},
   issn={0033-5606},
   review={\MR{248801}},
   doi={10.1093/qmath/20.1.235},
}
\bib{GS}{article}{
   author={Gersten, S. M.},
   author={Short, H. B.},
   title={Rational subgroups of biautomatic groups},
   journal={Ann. of Math. (2)},
   volume={134},
   date={1991},
   number={1},
   pages={125--158},
   issn={0003-486X},
   review={\MR{1114609}},
   doi={10.2307/2944334},
}


\bib{GP}{article}{
   author={Godelle, Eddy},
   author={Paris, Luis},
   title={Basic questions on Artin-Tits groups},
   conference={Configuration spaces},
      series={CRM Series},
      volume={14},
      publisher={Ed. Norm., Pisa},
   date={2012},
   pages={299--311},
   review={\MR{3203644}},
}


\bib{G-M}{article}{
   author={Gonz\'{a}lez-Meneses, Juan},
   title={New presentations of surface braid groups},
   journal={J. Knot Theory Ramifications},
   volume={10},
   date={2001},
   number={3},
   pages={431--451},
   issn={0218-2165},
   review={\MR{1825967}},
   doi={10.1142/S0218216501000949},
}


 \bib{FM}{book}{
    author={Farb, Benson},
    author={Margalit, Dan},
    title={A primer on mapping class groups},
    series={Princeton Mathematical Series},
    volume={49},
    publisher={Princeton University Press, Princeton, NJ},
    date={2012},
}


\bib{FG}{article}{
   author={Frohman, Charles},
   author={Gelca, R\u{a}zvan},
   title={Skein modules and the noncommutative torus},
   journal={Trans. Amer. Math. Soc.},
   volume={352},
   date={2000},
   number={10},
   pages={4877--4888},
   issn={0002-9947},
   review={\MR{1675190}},
   doi={10.1090/S0002-9947-00-02512-5},
}


\bib{algtop}{book}{
   author={Hatcher, Allen},
   title={Algebraic topology},
   publisher={Cambridge University Press, Cambridge},
   date={2002},
   pages={xii+544},
   isbn={0-521-79160-X},
   isbn={0-521-79540-0},
   review={\MR{1867354}},
}


\bib{Hikami}{article}{
   author={Hikami, Kazuhiro},
   title={Generalized double affine Hecke algebra for double torus},
   journal={Lett. Math. Phys.},
   volume={114},
   date={2024},
   number={4},
   pages={Paper No. 102, 16},
   issn={0377-9017},
   review={\MR{4783148}},
   doi={10.1007/s11005-024-01848-2},
}


\bib{holt2005handbook}{book}{
   author={Holt, Derek F.},
   author={Eick, Bettina},
   author={O'Brien, Eamonn A.},
   title={Handbook of computational group theory},
   series={Discrete Mathematics and its Applications (Boca Raton)},
   publisher={Chapman \& Hall/CRC, Boca Raton, FL},
   date={2005},
   pages={xvi+514},
   isbn={1-58488-372-3},
   review={\MR{2129747}},
   doi={10.1201/9781420035216},
}


\bib{IR-kpi1}{article}{
   author={Ion, Bogdan},
   author={Roller, Eve},
  title = {The $K(\pi,1)$ conjecture for double affine Artin groups of type $A$ and $C$},  
  journal={},
  volume={}, 
  date = {2026},
  number={}, 
  pages={24 pg.}, 
  status={arXiv: 2612.22192},
}


\bib{IS}{article}{
   author={Ion, Bogdan},
   author={Sahi, Siddhartha},
   title={Double affine Hecke algebras and congruence groups},
   journal={Mem. Amer. Math. Soc.},
   volume={268},
   date={2020},
   number={1305},
   pages={xi+90 pp},
   doi={10.1090/memo/1305},
}


\bib{JS}{article}{
   author={Jankiewicz, Kasia},
   author={Schreve, Kevin},
   title={The $K(\pi,1)$-conjecture implies the center conjecture for Artin
   groups},
   journal={J. Algebra},
   volume={615},
   date={2023},
   pages={455--463},
   issn={0021-8693},
   review={\MR{4511347}},
   doi={10.1016/j.jalgebra.2022.10.024},
}


\bib{JN}{book}{
   author={Jankins, Mark},
   author={Neumann, Walter D.},
   title={Lectures on Seifert manifolds},
   series={Brandeis Lecture Notes},
   volume={2},
   publisher={Brandeis University, Waltham, MA},
   date={1983},
   pages={i+84+27},
   review={\MR{0741334}},
}


\bib{KZ}{article}{
   author={Koornwinder, Tom H.},
   title={Zhedanov's algebra $\rm AW(3)$ and the double affine Hecke algebra
   in the rank one case. II. The spherical subalgebra},
   journal={SIGMA Symmetry Integrability Geom. Methods Appl.},
   volume={4},
   date={2008},
   pages={Paper 052, 17},
   review={\MR{2425640}},
   doi={10.3842/SIGMA.2008.052},
}



\bib{MS-2}{article}{
   author={Morton, Hugh},
   author={Samuelson, Peter},
   title={The HOMFLYPT skein algebra of the torus and the elliptic Hall
   algebra},
   journal={Duke Math. J.},
   volume={166},
   date={2017},
   number={5},
   pages={801--854},
   issn={0012-7094},
   review={\MR{3626565}},
   doi={10.1215/00127094-3718881},
}



\bib{morton2021dahas}{article}{
   author={Morton, H. R.},
   author={Samuelson, Peter},
   title={DAHAs and skein theory},
   journal={Comm. Math. Phys.},
   volume={385},
   date={2021},
   number={3},
   pages={1655--1693},
   issn={0010-3616},
   review={\MR{4283999}},
   doi={10.1007/s00220-021-04052-8},
}


\bib{OAI-Artin}{article}{
   author={OpenAI},
   title={Harmonic heights and the Artin $K(\pi,1)$ conjecture},
   status={OpenAI Math Release preprint, \href{https://github.com/openai/math/blob/main/preprints/Harmonic-heights-and-the-Artin-K-pi-1-conjecture-September-23-2026/paper.pdf}{version of September 23, 2026}; main result formalized in Lean},
   date={2026},
   journal={},
   pages={62 pg.}, 
}




\bib{R-thesis}{book}{
   author={Roller, Evelyn},
   title={The Braid Skein Algebra of the Heisenberg Manifold},
   publisher={Thesis (Ph.D.)--University of Pittsburgh},
   note={ProQuest LLC, Ann Arbor, MI},
   date={2025},
   pages={96},
   isbn={9798314867921},
}


\bib{lek-thesis}{book}{
   author={van der Lek, Harm},
   title={The homotopy type of complex hyperplane complements},
   publisher={Thesis (Ph.D.)--Katholieke Universiteit Nijmegen},
   date={1983},
   pages={146},
}


\bib{Sam-thesis}{book}{
   author={Samuelson, Peter Curtis},
   title={Kauffman bracket skein modules and the quantum torus},
   publisher={Thesis (Ph.D.)--Cornell University},
   note={ProQuest LLC, Ann Arbor, MI},
   date={2012},
   pages={126},
   isbn={978-1267-71740-5},
   review={\MR{3103587}},
}


\bib{SV}{article}{
   author={Schiffmann, O.},
   author={Vasserot, E.},
   title={The elliptic Hall algebra, Cherednik Hecke algebras and Macdonald
   polynomials},
   journal={Compos. Math.},
   volume={147},
   date={2011},
   number={1},
   pages={188--234},
   issn={0010-437X},
   review={\MR{2771130}},
   doi={10.1112/S0010437X10004872},
}


\bib{scott}{article}{
   author={Scott, Peter},
   title={The geometries of $3$-manifolds},
   journal={Bull. London Math. Soc.},
   volume={15},
   date={1983},
   number={5},
   pages={401--487},
   issn={0024-6093},
   review={\MR{0705527}},
   doi={10.1112/blms/15.5.401},
}


\bib{Ter}{article}{
   author={Terwilliger, Paul},
   title={The universal Askey-Wilson algebra and DAHA of type
   $(C^\vee_1,C_1)$},
   journal={SIGMA Symmetry Integrability Geom. Methods Appl.},
   volume={9},
   date={2013},
   pages={Paper 047, 40},
   review={\MR{3116183}},
   doi={10.3842/SIGMA.2013.047},
}


\bib{XM}{book}{
   author={Xicotencatl Merino, Miguel A.},
   title={Orbit configuration spaces, infinitesimal braid relations in
   homology and equivariant loop spaces},
   publisher={Thesis (Ph.D.)--University of Rochester},
   note={ProQuest LLC, Ann Arbor, MI},
   date={1997},
   pages={116},
   isbn={978-0591-37428-5},
}

\end{biblist}
\end{bibdiv}
\end{document}